\documentclass[12pt,reqno]{amsart}
\usepackage{amsmath,amsthm,amsfonts,amssymb,color}
\usepackage{txfonts}
\usepackage{tikz}
\usetikzlibrary{arrows.meta}
\definecolor{transfer}{RGB}{21,74,108}
\usepackage{needspace}
\definecolor{linkblue}{rgb}{0.00,0.00,0.62}
\usepackage[colorlinks=true,linkcolor=linkblue,citecolor=linkblue,
  urlcolor=linkblue,pagebackref,hypertexnames=false]{hyperref}
\hypersetup{pdftitle={Coefficient multipliers, multiplicative defects and superposition on Hardy and weighted Bergman spaces},pdfauthor={Jihua Sun}}
\renewcommand*{\backrefalt}[4]{\ifcase #1\or
  \hspace{.3em}{\footnotesize(Cited on p.~#2.)}\else
  \hspace{.3em}{\footnotesize(Cited on pp.~#2.)}\fi}
\allowdisplaybreaks[2]
\numberwithin{equation}{section}
\newtheorem{theorem}{Theorem}[section]
\newtheorem{proposition}[theorem]{Proposition}
\newtheorem{lemma}[theorem]{Lemma}
\newtheorem{corollary}[theorem]{Corollary}
\theoremstyle{definition}
\newtheorem{example}[theorem]{Example}
\theoremstyle{remark}
\newtheorem{remark}[theorem]{Remark}
\newcommand{\D}{\mathbb D}
\newcommand{\T}{\mathbb T}
\newcommand{\NN}{\mathbb N}
\newcommand{\X}{X_\gamma}
\newcommand{\Xo}{X_\gamma^0}
\newcommand{\A}{\mathcal A}
\newcommand{\B}{\mathbb B}
\newcommand{\HH}{\mathcal H}
\newcommand{\PP}{\mathcal P}
\newcommand{\Nop}{\mathcal N_{\Phi,a}}
\newcommand{\Cop}{\mathcal C_{\Phi,a}}
\newcommand{\Rop}{\mathcal R_{a,b,m}}
\newcommand{\Lop}{\mathcal L_{a,b,m}}
\newcommand{\ellg}{\ell^2_{\gamma,+}}
\newcommand{\nm}[1]{\lVert #1\rVert}
\newcommand{\xnorm}[1]{\lVert #1\rVert_\gamma}
\newcommand{\np}[1]{\lVert #1\rVert_{\gamma,+}}
\newcommand{\ess}[1]{\lVert #1\rVert_{\mathrm e}}
\newcommand{\restr}[2]{\lVert #1|_{#2}\rVert_2}
\newcommand{\dd}{\,d}
\DeclareMathOperator{\dist}{dist}
\DeclareMathOperator{\ran}{ran}
\title[Coefficient multipliers and multiplicative defects]
{Coefficient multipliers, multiplicative defects and\\
superposition on Hardy and weighted Bergman spaces}
\author[J. Sun]{Jihua Sun}
\address{School of Mathematics and Statistics, Guangdong University of Technology,
Guangzhou 510520, Guangdong, P.~R.~China}
\email{2112414014@mail2.gdut.edu.cn}
\subjclass[2020]{Primary 47B38, 47H30. Secondary 30H10, 30H20, 46G25}
\keywords{Coefficient multiplier, Hadamard product, multiplicative defect,
superposition operator, essential norm, weighted Bergman space}
\date{\today}

\begin{document}
\baselineskip=16pt
\begin{abstract}
We characterize boundedness and compactness of $T_a(f^m)-(T_bf)^m$
on $H^2$ and weighted Bergman spaces by a dyadic test involving shifts
of $b$. For perturbations of rotations we compute the essential norm
of the quadratic defect. We determine when $f\mapsto T_a(\Phi\circ f)$
preserves the space for entire $\Phi$. For $\Phi(w)=e^w$ we characterize
the balls about zero with bounded or relatively compact images and
derive sharp asymptotics for the extremal coefficients of $e^f$.
\end{abstract}
\maketitle

\section{Introduction}\label{sec:intro}

\subsection{Spaces and notation}
Let $\D$ be the open unit disc, $\T=\partial\D$ and $\HH(\D)$ the space of
holomorphic functions on $\D$. Write $\widehat f(n)=[z^n]f=f^{(n)}(0)/n!$ for the $n$th
Taylor coefficient of $f$ at the origin. For $\gamma\ge0$ put
\[
 \X=\left\{f\in\HH(\D):
 \xnorm f^2=\sum_{n=0}^\infty\frac{|\widehat f(n)|^2}{(n+1)^{2\gamma}}<\infty\right\}.
\]
By Parseval's identity, $X_0=H^2$. For $\alpha>-1$ and $0<p<\infty$,
$A^p_\alpha$ consists of the holomorphic functions in
$L^p((\alpha+1)(1-|z|^2)^\alpha\dd A)$, where $dA$ is normalized area
measure on $\D$. In $A^2_\alpha$ the monomials are orthogonal and
$\nm{z^n}_{A^2_\alpha}^2=\Gamma(\alpha+2)\Gamma(n+1)/\Gamma(n+\alpha+2)$
\cite{Duren,DSbook,Zhu}. Thus $\X=A^2_{2\gamma-1}$ with equivalent
norms for $\gamma>0$, isometrically for $\gamma=1/2$. Unless otherwise
stated we use $\xnorm{\cdot}$.

For a complex sequence $a=(a_n)_{n\ge0}$ satisfying
\begin{equation}\label{eq:growth}
 \limsup_{n\to\infty}|a_n|^{1/n}\le1,
\end{equation}
the Hadamard product with $\sum_{n\ge0}a_nz^n$ defines the coefficient
multiplier $T_af(z)=\sum_{n\ge0}a_n\widehat f(n)z^n$ on $\HH(\D)$.
For two such sequences $a,b$ and an integer $m\ge2$ define
\[
 \Rop(f)=T_a(f^m)-(T_bf)^m .
\]
The difference is taken in $\HH(\D)$ and may belong to $\X$ even if
neither term does. For $b=0$ we write $P_{a,m}(f)=T_a(f^m)$, and
for $b=a$ we write $Q_{a,m}=\mathcal R_{a,a,m}$. Replacing $w^m$
in these two maps by an entire function $\Phi$ gives, respectively,
\[
 \Nop(f)=T_a(\Phi\circ f),\qquad
 \Cop(f)=T_a(\Phi\circ f)-\Phi\circ(T_af).
\]
We call a map bounded if it takes bounded sets to bounded sets, and
compact if it is continuous and takes bounded sets to relatively compact sets.
Unless otherwise specified, balls are centred at the origin.

Let $\NN=\{1,2,\ldots\}$. Write $c_0$ for the space of sequences tending to
zero. We take $N=1,2,4,\ldots$ and $I_N=[N,2N)\cap\NN$.
Set $s=\gamma+1/2$ and $\beta_m=s(m-1)-1/2$. Define
\[
 D_m(a;N)=N^{\beta_m}\restr a{I_N},\qquad
 \np e^2=\sum_{n=0}^\infty(n+1)^{2\gamma}|e_n|^2 .
\]
Write $\ellg=\{e:\np e<\infty\}$.
For $\lambda\in\T$, the symbol $\chi_\lambda=(\lambda^n)_{n\ge0}$
induces the isometry $U_\lambda f(z)=f(\lambda z)$ on $\X$.

\subsection{Background}
Hardy and Littlewood \cite{HL} characterized the coefficient multipliers
from $H^1$ to $\ell^2$. See Duren and Shields \cite[Theorem~2(i)]{DS}
for $H^p$, $0<p<1$, and Jevti\'c and Pavlovi\'c
\cite[Theorem~5.6(i)]{JP} for mixed norms.
For fixed $m$, these results give the criterion $\sup_N D_m(a;N)<\infty$
for boundedness of $P_{a,m}$. Indeed, polarization and factorization
reduce the problem to multipliers on $H^{2/m}$ for $\gamma=0$ and
$A^{2/m}_{2\gamma-1}$ for $\gamma>0$. In the latter case iterate
\cite[Theorem~4]{KR} and take $p=q=2/m$, $\alpha=m\gamma$, target
exponent $2$ and symbol $((n+1)^{-\gamma}a_n)$ in \cite{JP}. The
resulting exponent is $m\gamma+m/2-1-\gamma=\beta_m$.
For compact multipliers from $H^1$ to $H^2$ and from $A^1_0$ to $A^2_0$,
see Buckley, Ramanujan and Vukoti\'c \cite[Theorem~13]{BRV}.
Karapetrovi\'c and Mashreghi \cite{KM} studied Hadamard products in weighted
Bergman spaces. Liu \cite{Liu} considered the effects of coefficient phases
on linear multiplier norms and the approximation of multipliers by
Fej\'er means.

Heath \cite{Heath} studied compactness of the bilinear map
$(f,g)\mapsto Tf\,Tg-T(fg)$ between Banach algebras. On spaces of analytic
functions, almost multiplicativity requires $T(fg)=Tf\,Tg$ whenever $f,g$
and $fg$ belong to the space. Revisiting a theorem of H.~J.~Schwartz,
Behera, Liu and Muthukumar
\cite[Theorem~2.5]{BLM} characterize such nonzero bounded operators on
$H^p$, $1\le p<\infty$, as composition operators. For $A^2_\alpha$ see
Gupta and Yadav \cite{GY}. Here $\X$ is not closed under multiplication,
but $T_a(fg)$ and $T_af\,T_ag$ are always defined in $\HH(\D)$.

The degree and growth of $\Phi$ govern the action of superposition
operators on analytic function spaces \cite{BV,Camera,CG}.
Boyd and Rueda \cite[Theorems~3.5 and~3.6]{BR} relate boundedness and
compactness of holomorphic superposition operators to their homogeneous
terms. Their notion of compactness is local. We study the image of
every bounded set, which requires control of the estimates for
$P_{a,m}$ as $m$ varies.

\subsection{Main questions}
How much can the two terms of $\Rop$ cancel? For $a=b$ and $m=2$,
\[
 [z^n]Q_{a,2}(f)=\sum_{j=0}^n(a_n-a_ja_{n-j})
                       \widehat f(j)\widehat f(n-j).
\]
To detect cancellation in this sum, we test on polynomials supported
on long intervals of frequencies.
When $\sup_N D_m(a;N)=\infty$, boundedness of $Q_{a,m}$ forces
$a=\chi_\lambda+e$ with $e\in\ellg$ for $m=2$, and $a=c\chi_\lambda$
with $c^{m-1}=1$ for $m\ge3$. For fixed $\lambda$, the correspondence
$e\mapsto Q_{\chi_\lambda+e,2}$ is an isometry modulo compact polynomials.

With independent symbols the defect can be compact even when neither
term maps $\X$ into itself. For fixed $b$ we find all admissible $a$
by averaging $b_{k_1}\cdots b_{k_m}$ over $k_1+\cdots+k_m=n$ with
suitable weights. Moving powers of $z$ between factors preserves their
product and gives an estimate of the error depending only on $b$.

For entire $\Phi$, the inclusion $\Nop(\X)\subset\X$ need not imply
boundedness on every ball. We distinguish these properties by a Fourier
projection in two variables. For $e^f$ the criterion at a given radius
involves windows of length comparable to $j^{(s+2)/(2s+2)}$ near
frequency $j$. A single multiple of a reproducing kernel gives the
lower bound throughout each window.

\subsection{Organization}
Section~\ref{sec:prelim} gives the estimates for powers used below.
Sections~\ref{sec:rigidity} and~\ref{sec:essential} treat a single
symbol (Theorems~\ref{th:single} and~\ref{th:essential}).
Section~\ref{sec:two} passes from rigidity and examples of cancellation
to the norm and essential norm estimates for arbitrary pairs
(Theorem~\ref{th:average}). Section~\ref{sec:entire} treats entire
functions, then specializes to the fixed-radius criterion
(Theorem~\ref{th:window}) and the asymptotics of extremal coefficients
(Proposition~\ref{prop:sharp}). Section~\ref{sec:stable} applies the
single-symbol classification to multipliers with closed range and
revisits the stability criteria in \cite{Wang}.

\section{Preliminaries}\label{sec:prelim}

Write $A\lesssim B$ if $A\le CB$ and $A\approx B$ if also $B\lesssim A$.
Constants may depend on $\gamma$ and, when fixed, on $m$.
For $E\subset\{0,1,\ldots\}$ let $\Pi_E$ retain the coefficients
with indices in $E$. We use $\Pi_{\le l}$ and $\Pi_{>l}$ for the
initial and tail projections. By the finite $\varepsilon$-net criterion,
a bounded set $F\subset\X$ is relatively compact if and only if
$\sup_{f\in F}\xnorm{\Pi_{>l}f}\to0$.

For a continuous $m$-homogeneous polynomial $P:\X\to\X$ let $\nm P$
be its supremum norm on the closed unit ball and $\ess P$ its distance
to the compact $m$-homogeneous polynomials. Then
\begin{equation}\label{eq:tailnorm}
 \ess P=\lim_{l\to\infty}\nm{\Pi_{>l}P}.
\end{equation}
Indeed, $\Pi_{\le l}P$ is compact, while for every compact $K$ of the
same degree, $\nm{\Pi_{>l}P}\le\nm{P-K}+\nm{\Pi_{>l}K}$ and the last
term tends to zero.

\subsection{Products and polarization}
For $\gamma\ge0$ each shift $f\mapsto z^j f$ is a contraction of $\X$.
Thus, for the analytic Wiener algebra
$\A=\{h:\nm h_\A=\sum_{n\ge0}|\widehat h(n)|<\infty\}$, we have
\[
 \xnorm{hf}\le\nm h_\A\xnorm f,\qquad
 \nm{T_ef}_\A\le\np e\xnorm f .
\]
The second inequality follows from Cauchy--Schwarz. In particular,
$T_e:\X\to\A$ is compact for $e\in\ellg$, by truncation of $e$.
Also, $\X$ embeds continuously into $\HH(\D)$ with the topology of uniform
convergence on compact sets, since
\[
 |f(z)|\le\xnorm f\left(\sum_{n\ge0}(n+1)^{2\gamma}|z|^{2n}\right)^{1/2}.
\]
For polynomials of degree at most $l$ this gives
$\nm f_\infty\lesssim(l+1)^s\xnorm f$ by truncating the sum.

The symmetric $m$-linear map associated with $\Rop$ is
\[
 \Lop(f_1,\ldots,f_m)=T_a\Big(\prod_{j=1}^m f_j\Big)-\prod_{j=1}^m T_bf_j.
\]
We use the following consequence of polarization \cite{Dineen}.

\begin{lemma}\label{lem:pol}
If $\Rop$ maps $\X$ into itself, then $\Lop:\X^m\to\X$ is bounded.
Moreover, $\Rop$ is compact if and only if $\Lop$ takes products of
bounded sets to relatively compact sets.
\end{lemma}
\begin{proof}
In $\HH(\D)$ the polarization identity gives
\[
 \Lop(f_1,\ldots,f_m)=
 \frac{1}{2^m m!}\sum_{\varepsilon_j=\pm1}
 \Big(\prod_{j=1}^m\varepsilon_j\Big)
 \Rop\Big(\sum_{j=1}^m\varepsilon_j f_j\Big).
\]
Hence the multilinear map takes values in $\X$. With all but one variable
fixed, its graph is closed since every output coefficient depends on
only finitely many input coefficients. The closed graph theorem gives
separate continuity, and successive applications of the uniform
boundedness principle give joint boundedness. The same identity and
restriction to the diagonal prove the assertion on compactness.
\end{proof}

\subsection{Powers followed by a multiplier}
To sum the homogeneous terms in Section~\ref{sec:entire}, we use
the scale $N/m$ and estimate the high frequencies separately.

For $a\in\ell^\infty$ and $m\ge2$ put
\[
 B_m(a)=\nm a_\infty+
 \sup_{N\ge m}(N/m)^{\beta_m}\restr a{I_N},\qquad
 M_m(a)=\sup_{\xnorm f\le1}\xnorm{P_{a,m}(f)}.
\]
A norm is interpreted as $+\infty$ if the indicated Taylor series does
not belong to $\X$. Denote by $M_m^0(a)$ the same supremum restricted
to $\Xo=\{f\in\X:f(0)=0\}$. For $L\ge1$ define
\[
 x_k=x_k(f)=(k+1)^{-\gamma}|\widehat f(k)|,\qquad
 V_L(f)=L^{-1/2}\sum_{k\ge0}x_k e^{-k/L}.
\]
Cauchy--Schwarz gives $V_L(f)\lesssim\xnorm f$ uniformly in $L$. By polynomial
approximation, $V_L(f)\to0$ as $L\to\infty$ for every $f\in\X$.

\begin{lemma}\label{lem:degree}
There is $C=C(\gamma)>1$ such that, for every $m\ge2$,
\begin{equation}\label{eq:degree}
 C^{-m} B_m(a)\le M_m(a)\le C^m B_m(a),\qquad
 B_m(a)\le\nm a_\infty+C^m M_m^0(a).
\end{equation}
For $K\ge1$ let $E_{m,K}=\bigcup_{N\ge Km} I_N$. If $B_m(a)<\infty$, then
\begin{equation}\label{eq:tail}
 \xnorm{\Pi_{E_{m,K}}P_{a,m}(f)}
 \le C^m B_m(a)\xnorm f^2
 \left(\sup_{L\ge K} V_L(f)\right)^{m-2},
\end{equation}
where a factor of exponent zero is read as one.
\end{lemma}
\begin{proof}
Fix $N\ge m$ and write $L=N/m$. For $L\ge2$ take
$g_L(z)=L^{\gamma-1/2}\sum_{L/2\le k\le3L}z^k$. Then $g_L(0)=0$ and
$\xnorm{g_L}\lesssim1$. For $n\in I_N$, set $p_0=0$, $p_m=n$, and choose
integers $p_j$ independently with $|p_j-jn/m|\le L/4$ for $1\le j<m$.
There are at least $L/4$ choices at each step. Every difference
$p_j-p_{j-1}$ lies in $[L/2,5L/2]$, and the differences determine the
chosen integers. Hence
\[
 [z^n]g_L^m\ge L^{m(\gamma-1/2)}(L/4)^{m-1}
 =4^{1-m}L^{ms-1}.
\]
Multiplication by $(n+1)^{-\gamma}$ gives a lower bound
$C^{-m}L^{\beta_m}$, since $ms-1-\gamma=\beta_m$ and
$m^{-\gamma}$ can be absorbed in $C^{-m}$. If $1\le L<2$, use
$g=z+z^2+z^3+z^4$. Every coefficient of $g^m$ in degrees $m$ through
$4m$ is at least one. After normalization the same lower bound follows,
with a larger $C$. Taking the block norm proves the estimate involving
$M_m^0(a)$. For $n<2m$ the polynomial $(1+z+z^2+z^3+z^4)^m$ gives
$|a_n|\le C^m M_m(a)$. The remaining indices lie in blocks $N\ge m$,
where $L^{\beta_m}\ge1$. This proves the first lower bound as well.

For the upper bound put $J_N=[N/m,2N)\cap\NN$. In any sum
$k_1+\cdots+k_m=n\in I_N$ at least one index belongs to $J_N$, and
$\prod_{i=1}^m(1+k_i)^\gamma\le(3L)^{m\gamma}$ by the arithmetic--geometric
mean inequality. Replacing $x_k$ by $x_k e^{-k/L}$ costs a factor
$e^{n/L}\le e^{2m}$. For each of the at most $m$ choices of this
index, apply Cauchy--Schwarz to the corresponding factor and one other,
and sum the remaining $m-2$ factors in $\ell^1$. This gives
\[
 (n+1)^{-\gamma}|[z^n]f^m|
 \le C^m L^{\beta_m}\restr x{J_N}\xnorm f\,V_L(f)^{m-2}.
\]
Indeed the power of $L$ is $(m-1)\gamma+(m-2)/2=\beta_m$.
After multiplication by $|a_n|$, take the $\ell^2$ norm on $I_N$.
Each positive integer belongs to at most $2+\log_2 m$ of the intervals
$J_N$. Squaring and summing over $N\ge Km$ proves \eqref{eq:tail},
after increasing $C$.

The complement of $E_{m,K}$ lies in $[0,2Km)$. Cauchy's estimate on
$|z|=1/2$ gives
\begin{equation}\label{eq:low}
 \xnorm{(I-\Pi_{E_{m,K}})P_{a,m}(f)}
 \le C_K^m\nm a_\infty\xnorm f^m
\end{equation}
with $C_K$ depending only on $K$ and $\gamma$. Taking $K=1$ and using
$V_L(f)\lesssim\xnorm f$ finishes the proof.
\end{proof}

For the rigidity argument we fix $m$ and choose $\sigma=2^{-l}\le1/(2m)$ and write
\[
 J_N^*=[\sigma N,2N)\cap\NN,\qquad
 v_N(z)=N^{\gamma-1/2}\sum_{k\in J_N^*}z^k.
\]
As $N\to\infty$, $\xnorm{v_N}\approx1$. For $n\in I_N$ we may choose the
first $m-1$ indices in $[\sigma N,N/m]$ and the last one is then in
$J_N^*$. Thus $[z^n]v_N^m\gtrsim N^{ms-1}$ for all large $N$, whence
\begin{equation}\label{eq:flat}
 \xnorm{\Pi_{I_N}P_{a,m}(v_N)}\gtrsim D_m(a;N).
\end{equation}

\begin{corollary}\label{cor:pure}
For $a\in\ell^\infty$, the map $P_{a,m}:\X\to\X$ is bounded if and only
if $\sup_N D_m(a;N)<\infty$. It is compact if and only if
$D_m(a;N)\to0$.
\end{corollary}
\begin{proof}
For fixed $m$ the first assertion follows from \eqref{eq:degree}.
If the blocks vanish, truncate $a$ just before a dyadic index $N_0$.
The discarded sequence $a'$ satisfies
$B_m(a')\le2\sup_{N\ge N_0}D_m(a;N)$ for $N_0\ge m$.
The truncated maps have finite-dimensional range and converge uniformly
on bounded sets by \eqref{eq:degree}. The converse follows from
\eqref{eq:flat} and uniform decay of tails on relatively compact sets.
\end{proof}

\begin{lemma}\label{lem:second}
If $\sup_N D_m(a;N)<\infty$, then $f\mapsto(T_af)^m$ is bounded on $\X$.
It is compact if $D_m(a;N)\to0$. When $m\ge3$, boundedness of the blocks
already implies $a\in\ellg$.
\end{lemma}
\begin{proof}
For $m\ge3$ we have $\beta_m-\gamma=(m-2)s>0$. The square of the
$\ellg$ norm on $I_N$ is at most a constant times
$N^{-2(m-2)s}D_m(a;N)^2$. Thus $T_a:\X\to\A$ is compact, and taking
powers in $\A$ proves the assertions.

Let $m=2$ and $B=|a_0|+\sup_N D_2(a;N)$. Write $F=T_af$,
$F_N=\Pi_{I_N}F$ and $F_{<N}=\Pi_{[0,N)}F$. Then
$\nm{F_N}_\infty\lesssim B\xnorm{\Pi_{I_N}f}$ and
$\nm{F_{<N}}_{H^2}\lesssim B\xnorm f$. The terms $F_N(2F_{<N}+F_N)$
have spectra in $[N,4N)$ and, together with $F(0)^2$, sum to $F^2$.
Finite overlap and Parseval's identity yield
\[
 \nm{F^2}_{H^2}^2
 \lesssim |F(0)|^4+B^2\xnorm f^2\sum_N\nm{F_N}_\infty^2
 \lesssim B^4\xnorm f^4.
\]
Consequently $T_a:\X\to H^4$ is bounded with norm at most $CB$.
If $D_2(a;N)\to0$, dyadic truncations converge in this operator norm.
Squaring is continuous from $H^4$ to $H^2\subset\X$, as required.
\end{proof}

\section{Rigidity of multiplicative defects}\label{sec:rigidity}

\begin{theorem}\label{th:auto}
Suppose $a,b$ satisfy \eqref{eq:growth}. If $\Rop(\X)\subset\X$, then
$a,b\in\ell^\infty$ and $\xnorm{\Rop(f)}\le C\xnorm f^m$ for all $f\in\X$.
In particular, for $Q_{a,m}$, mapping into $\X$, continuity as a self-map
and boundedness as a self-map are equivalent.
\end{theorem}
\begin{proof}
Lemma~\ref{lem:pol} gives the norm estimate and continuity. Test $\Lop$
on $(u_n,1,\ldots,1)$ and $(u_n,\ldots,u_n)$, where
$u_n=(n+1)^\gamma z^n$. We obtain
\[
 |a_n-b_0^{m-1}b_n|\le C,\qquad
 |a_{mn}-b_n^m|\le C\left(\frac{mn+1}{(n+1)^m}\right)^\gamma\le C.
\]
Writing $y_n=\max(1,|b_n|)$, we have $y_n^m\le D y_{mn}$ for some
$D\ge1$. Iteration gives
$y_n\le D^{\sum_{j=1}^k m^{-j}}y_{m^kn}^{m^{-k}}$.
For every fixed $n\ge1$ the last factor tends to one by
\eqref{eq:growth}. Thus $b$ is bounded, and the first inequality gives
the same conclusion for $a$.
\end{proof}

For $a_n=b_n=2^n$ the defect vanishes as a formal power series.
Yet $f(z)=(1-3z/4)^{-1}$ belongs to $H^2$ and $T_af$ has radius of
convergence $2/3$. This explains the growth hypothesis.

\subsection{A test on long intervals}
We use $J_N^*$ and $v_N$ from Section~\ref{sec:prelim}.

\begin{lemma}\label{lem:rig}
Let $\Rop$ be bounded on $\X$. Suppose that along a sequence of dyadic
integers tending to infinity,
\begin{equation}\label{eq:joint}
 D_m(a;N)\longrightarrow\infty,\qquad
 \restr b{J_N^*}\lesssim\restr a{I_N}.
\end{equation}
Then there are $\lambda\in\T$ and $c\ne0$ such that
\[
 b=c\chi_\lambda+e,\quad e\in\ellg \quad(m=2),\qquad
 b=c\chi_\lambda\quad(m\ge3).
\]
If $a=b$, then $c^{m-1}=1$ in either case.
\end{lemma}
\begin{proof}
Put $F_N=T_bv_N$. Its $m$th power has no frequencies below $m\sigma N$.
Thus
\[
 \xnorm{F_N^m}\lesssim
 N^{-\gamma}\nm{F_N}_{H^2}\nm{F_N}_\infty^{m-1}
 =N^{-1/2}\restr b{J_N^*}\nm{F_N}_\infty^{m-1}.
\]
By \eqref{eq:flat} and boundedness of $\Rop$, the left side is at least
$c_1 D_m(a;N)-c_2$ for some $c_1,c_2>0$. Since
$\beta_m+1/2=s(m-1)$, \eqref{eq:joint} yields
$\nm{F_N}_\infty\gtrsim N^s$.

Choose $\eta_N\in\T$ at which $|F_N|$ attains its maximum. By
Theorem~\ref{th:auto} both symbols are bounded. Passing to a subsequence
we may assume that $\eta_N\to\eta\in\T$ and
\[
 \frac1N\sum_{k\in J_N^*}a_k\eta_N^k\longrightarrow A,\qquad
 \frac1N\sum_{k\in J_N^*}b_k\eta_N^k\longrightarrow B.
\]
The second average equals $N^{-s}F_N(\eta_N)$, so $B\ne0$.
The functionals
$\ell_N(h)=N^{-s}\sum_{n\in J_N^*}\eta_N^n\widehat h(n)$
have uniformly bounded norms on $\X$ by Cauchy--Schwarz.

Define $L(p)=p(1)$ and $M(p)=(T_bp)(\eta)$ on the polynomials.
We claim that
\begin{equation}\label{eq:functionals}
 \left|A\prod_{i=1}^{m-1} L(p_i)-B\prod_{i=1}^{m-1} M(p_i)\right|
 \lesssim\prod_{i=1}^{m-1}\xnorm{p_i}.
\end{equation}
Indeed, apply $\ell_N$ to $\Lop(v_N,p_1,\ldots,p_{m-1})$. For $p_i=z^{j_i}$
and $j=\sum_i j_i$ the result is
\[
 \frac1N\sum_{\substack{k\in J_N^*\\ k+j\in J_N^*}}
 \left(a_{k+j}-b_k\prod_i b_{j_i}\right)\eta_N^{k+j}
 \ \longrightarrow\ A-B\eta^j\prod_i b_{j_i}.
\]
The omitted endpoints contribute $O(j/N)$ for fixed indices.
Multilinearity and Lemma~\ref{lem:pol} prove \eqref{eq:functionals}.

By duality, $p\mapsto\sum d_j\widehat p(j)$ is bounded in the $\X$
norm exactly when $d\in\ellg$. Thus $L$ and $M$ are both unbounded,
since $b\in\ellg$ would give $B=0$ by Cauchy--Schwarz.
Taking all $p_i$ equal in \eqref{eq:functionals} now shows that $A\ne0$.

For $m=2$, \eqref{eq:functionals} gives
$(A-Bb_j\eta^j)_{j\ge0}\in\ellg$. This is the asserted representation
with $\lambda=\bar\eta$ and $c=A/B$. For $m\ge3$ fix $p_1$ with
$L(p_1)=0$ and let $p_2=\cdots=p_{m-1}$ range over unit polynomials on
which $|M|$ tends to infinity. Then $M(p_1)=0$. Applying this to
$p-L(p)1$ gives $M=cL$ with $c=M(1)\ne0$. Consequently
$b_j=c\bar\eta^j$, and the unboundedness of $L$ in
\eqref{eq:functionals} forces $A=Bc^{m-1}$. For $a=b$ the two averages
are equal, proving the last assertion.
\end{proof}

\subsection{Classification for a single symbol}

\begin{theorem}\label{th:single}
Let $m\ge2$ and assume \eqref{eq:growth}. The map $Q_{a,m}$ is bounded
on $\X$ if and only if exactly one of the following conditions holds.
\begin{itemize}
\item[\rm (i)] $\sup_N D_m(a;N)<\infty$.
\item[\rm (ii)] For some $\lambda\in\T$,
\[
 \begin{cases}
 a=\chi_\lambda+e,\quad e\in\ellg,&m=2,\\
 a=c\chi_\lambda,\quad c^{m-1}=1,&m\ge3.
 \end{cases}
\]
\end{itemize}
The rotation in {\rm(ii)} is unique. Moreover, $Q_{a,m}$ is compact if
and only if $D_m(a;N)\to0$ or $a=c\chi_\lambda$ with $\lambda\in\T$ and
$c^{m-1}=1$. In the latter case $Q_{a,m}=0$.
\end{theorem}
\begin{proof}
Suppose $Q_{a,m}$ is bounded and (i) fails. Choose dyadic $N$
along which $D_m(a;N)=\max_{M\le N}D_m(a;M)\to\infty$. Since $J_N^*$ is the union of $I_{2^{-j}N}$ for
$0\le j\le l$ when $N$ is large, we have
\[
 \restr a{J_N^*}^2\le
 \sum_{j=0}^l 2^{2j\beta_m}\restr a{I_N}^2.
\]
Lemma~\ref{lem:rig} with $b=a$ proves (ii). In (ii), $|a_n|\to1$, so
$D_m(a;N)\approx N^{s(m-1)}$ for large $N$. Moreover, the ratios
$a_{n+1}/a_n$ are eventually defined and tend to $\lambda$. This proves
disjointness and uniqueness.

Condition (i) implies $a\in\ell^\infty$ and gives boundedness by
Corollary~\ref{cor:pure} and Lemma~\ref{lem:second}. In (ii) the exact
symbols give zero. For $m=2$, with $E=T_e$ and $U=U_\lambda$, we have
\begin{equation}\label{eq:rotation}
 Q_{\chi_\lambda+e,2}(f)=P_{e,2}(f)-2(Uf)(Ef)-(Ef)^2.
\end{equation}
Since $D_2(e;N)\le\np{\Pi_{I_N}e}\to0$, $P_{e,2}$ is compact.
Also $E:\X\to\A$ is compact, so the last term is compact and the
middle term is bounded by the product inequality of
Section~\ref{sec:prelim}.

If $D_m(a;N)\to0$, both terms are compact by the same corollary and
lemma. Conversely, assume (i) and compactness of $Q_{a,m}$. Then
$\restr a{J_N^*}\lesssim N^{-\beta_m}$ and
\[
 \nm{T_av_N}_\infty\lesssim N^{\gamma-\beta_m}\lesssim1,\qquad
 \nm{T_av_N}_{H^2}\lesssim N^{\gamma-1/2-\beta_m}\lesssim N^{-1/2}.
\]
It follows that $\xnorm{(T_av_N)^m}\to0$. All frequencies of
$Q_{a,m}(v_N)$ are at least $m\sigma N$, so compactness forces
$\xnorm{Q_{a,m}(v_N)}\to0$. Now \eqref{eq:flat} gives $D_m(a;N)\to0$.

It remains to consider (ii) with $m=2$. Fix $j\ge0$ and apply the
compact bilinear map of Lemma~\ref{lem:pol} to $z^j$ and
$(n+1)^\gamma z^n$. The output is supported at $n+j$ and its norm is
$((n+1)/(n+j+1))^\gamma |a_{n+j}-a_ja_n|$. This tends to zero.
Since $a_n=\lambda^n+o(1)$, it follows that $a_j=\lambda^j$.
\end{proof}

\begin{example}\label{ex:phase}
Take $a_0=1$ and $a_n=e^{i/n}$ for $n\ge1$. Although $|a_n|=1$ for every
$n$, $Q_{a,2}$ is bounded and noncompact on $H^2$, and fails to map
$A^2_0$ into itself. In fact $\lambda=1$ is the only possible rotation
and $n|a_n-1|\to1$. The cubic defect fails to map either space
into itself. To see cancellation for a single input, take
$f(z)=(1-z)^{-1/3}\in H^2$. Then $f^2\notin H^2$, so
$T_a(f^2)\notin H^2$ by unimodularity. Since $Q_{a,2}(f)\in H^2$,
also $(T_af)^2\notin H^2$.
\end{example}

For the fractional integral multiplier $a_n=(n+1)^{-\alpha}$, $\alpha>0$,
we have $D_m(a;N)\approx N^{s(m-1)-\alpha}$. Since $a\in c_0$,
Theorem~\ref{th:single} gives boundedness of $Q_{a,m}$ precisely for
$\alpha\ge s(m-1)$ and compactness precisely for $\alpha>s(m-1)$.
The same thresholds hold for $P_{a,m}$ by Corollary~\ref{cor:pure}.

\section{An exact essential norm for perturbed rotations}\label{sec:essential}

Only the mixed term in \eqref{eq:rotation} can fail to be compact.
Write $\PP({}^2\X;\X)$ for the continuous quadratic homogeneous
polynomials $\X\to\X$ and $\PP_K({}^2\X;\X)$ for the compact ones.

\begin{theorem}\label{th:essential}
For fixed $\lambda\in\T$ and $e,h\in\ellg$,
\[
 \ess{Q_{\chi_\lambda+e,2}-Q_{\chi_\lambda+h,2}}=\np{e-h}.
\]
In particular, $e\mapsto[Q_{\chi_\lambda+e,2}]$ is a linear isometry of
$\ellg$ into $\PP({}^2\X;\X)/\PP_K({}^2\X;\X)$.
\end{theorem}
\begin{proof}
By \eqref{eq:rotation} the class of the difference is represented by
$-G_d(f)=-2(U_\lambda f)(T_df)$ with $d=e-h$. This proves linearity
in the quotient. Since $\nm{G_d}\le2\np d$, it suffices to compute
$\ess{G_d}$ for finitely supported $d$.

Suppose $d\ne0$ is supported on $[0,l]$. Write $f=g+u$ with
$g=\Pi_{\le l}f$. The polynomial $2(U_\lambda g)(T_dg)$ in $f$ has
finite-dimensional range. Subtracting it leaves
$S(f)=2(U_\lambda u)(T_dg)$, and orthogonality gives
\[
 \xnorm{S(f)}\le2\np d\xnorm u\xnorm g\le\np d\xnorm f^2.
\]
For the reverse inequality choose the unit polynomial
\[
 g(z)=\frac1{\np d}\sum_{j=0}^l(j+1)^{2\gamma}\overline{d_j}z^j,
 \qquad p=T_dg.
\]
Then $p(1)=\np d$. For $N>l$ set
\[
 u_N(z)=c_N\sum_{k=N}^{2N-1}\lambda^{-k}z^k,\qquad
 c_N=\left(\sum_{k=N}^{2N-1}(k+1)^{-2\gamma}\right)^{-1/2}.
\]
The vector $f_N=(g+u_N)/\sqrt2$ has norm one and
$S(f_N)=p\,U_\lambda u_N$. Each coefficient of this product for
$N+l\le n<2N$ equals $c_Np(1)$. Therefore
\[
 \xnorm{\Pi_{[N+l,2N)}S(f_N)}^2
 =|p(1)|^2
 \frac{\sum_{n=N+l}^{2N-1}(n+1)^{-2\gamma}}
      {\sum_{n=N}^{2N-1}(n+1)^{-2\gamma}}
 \longrightarrow \np d^2.
\]
Indeed, the omitted $l$ weights account for $O_\gamma(l/N)$ of the sum.
Hence $\ess{S}\ge\np d$ by \eqref{eq:tailnorm}.
\end{proof}

\begin{example}
If $T_af=f+f(0)$, then $T_a-I$ has rank one, whereas
$Q_{a,2}(f)=-2f(0)f$. Theorem~\ref{th:essential} gives
$\ess{Q_{a,2}}=1$ for every $\gamma\ge0$. Its polynomial norm is $2$, as
seen by testing the constant function $1$.
\end{example}

\begin{corollary}
For $A^2_\alpha$, $\alpha>-1$, with its normalized integral norm set
$w_n=\Gamma(\alpha+2)\Gamma(n+1)/\Gamma(n+\alpha+2)$.
If $\sum_n (|e_n|^2+|h_n|^2)/w_n<\infty$, then for $\lambda\in\T$,
\[
 \ess{Q_{\chi_\lambda+e,2}-Q_{\chi_\lambda+h,2}}^2
 =\sum_{n\ge0}\frac{|e_n-h_n|^2}{w_n}.
\]
\end{corollary}
\begin{proof}
With $\gamma=(\alpha+1)/2$, equivalence of the norms preserves
compactness. For the exact value, use $w_{n+1}/w_n=(n+1)/(n+\alpha+2)<1$
and $\nm{T_dg}_\A\le(\sum |d_j|^2/w_j)^{1/2}\nm g_{A^2_\alpha}$ in the
upper estimate of Theorem~\ref{th:essential}. For the lower estimate,
take $d=e-h\ne0$ of finite support as in that proof and set
\[
 \widehat g(j)=\frac{\overline{d_j}}{w_j(\sum_k |d_k|^2/w_k)^{1/2}},
 \qquad c_N=\left(\sum_{k=N}^{2N-1}w_k\right)^{-1/2}.
\]
Since $w_k\approx N^{-2\gamma}$ on $I_N$, the omitted $l$ terms still
account for $O_\alpha(l/N)$ of the sum. Approximation by finite
sequences completes the proof.
\end{proof}

\section{Two independent coefficient multipliers}\label{sec:two}

\subsection{Rigidity and the mass of dyadic blocks}
To apply Lemma~\ref{lem:rig} to independent symbols, define for $a\in\ell^\infty$
\[
 \Delta(a)=\limsup_{N\to\infty}\frac1N\sum_{n\in I_N}|a_n|^2 .
\]
If $\Delta(a)>0$, then \eqref{eq:joint} holds along a subsequence
for every bounded $b$.

\Needspace{11\baselineskip}
\begin{theorem}\label{th:two}
Let $a,b\in\ell^\infty$ and assume the condition for the indicated
values of $\gamma$ and $m$.
\begin{itemize}
\item[\rm (i)] If $\gamma>0$, at least one of $a,b$ lies outside $c_0$.
\item[\rm (ii)] If $\gamma=0$ and $m\ge3$, then $a\notin c_0$ or $\Delta(b)>0$.
\item[\rm (iii)] If $\gamma=0$ and $m=2$, then $\max\{\Delta(a),\Delta(b)\}>0$.
\end{itemize}
Then $\Rop$ is bounded on $\X$ if and only if, for some $c\ne0$ and
$\lambda\in\T$,
\[
 a=c^m\chi_\lambda+h,\qquad \sup_N D_m(h;N)<\infty,
 \qquad
 b=\begin{cases}
 c\chi_\lambda+e,\quad e\in\ellg,&m=2,\\
 c\chi_\lambda,&m\ge3.
 \end{cases}
\]
The parameters $c$ and $\lambda$ are unique.
\end{theorem}
\begin{proof}
Assume boundedness. We first show that $\Delta(a)>0$.
If $\gamma>0$, testing on $(n+1)^\gamma z^n$ gives
$|a_{mn}-b_n^m|\lesssim(n+1)^{-(m-1)\gamma}$.
Thus in case (i) we necessarily have $a\notin c_0$.

Suppose $\beta_m>0$ and $a\notin c_0$. For $n\in I_N$ the count
preceding \eqref{eq:flat} gives $[z^n]v_N^m\gtrsim N^{ms-1}$.
For the corresponding coefficient of $(T_bv_N)^m$, fix the first index
$k$ and bound the other $m-1$ factors of the symbol by $\nm b_\infty$.
There are at most $(2N)^{m-2}$ choices of the remaining indices.
Since $|[z^n]\Rop(v_N)|\lesssim N^\gamma$, division by $N^{ms-1}$ gives
\[
 |a_n|\lesssim N^{-\beta_m}+\frac1N\sum_{k\in J_N^*}|b_k|.
\]
If $\Delta(b)=0$, Cauchy--Schwarz on the fixed number of dyadic blocks
in $J_N^*$ makes the right side tend to zero uniformly in $n\in I_N$.
This contradicts $a\notin c_0$. Thus in each of (i)--(iii) we have
either $\Delta(a)>0$ or $\Delta(b)>0$.

If $\Delta(b)>0$, along blocks with $\sum_{I_N}|b_k|^2\gtrsim N$ take
$p_N=N^{\gamma-1/2}\sum_{k\in I_N}\overline{b_k}z^k$.
Then $\xnorm{p_N}\lesssim1$ and $(T_bp_N)(1)\gtrsim N^s$.
The degree estimate of Section~\ref{sec:prelim} gives
$\xnorm{(T_bp_N)^m}\gtrsim N^{s(m-1)}$. The coefficients of $p_N^m$
are bounded in modulus by $C N^{ms-1}$, by counting at most $N^{m-1}$
tuples for each coefficient. Consequently
\[
 N^{s(m-1)}\lesssim 1+\xnorm{T_a(p_N^m)}
 \lesssim 1+N^{\beta_m}\restr a{[mN,2mN)} .
\]
Thus the last interval carries squared mass at least a constant times $N$.
It meets at most two dyadic blocks of lengths comparable to $N$, and
$\Delta(a)>0$ follows.

Now $\Delta(a)>0$, so Lemma~\ref{lem:rig} gives the asserted
form of $b$. Put $h=a-c^m\chi_\lambda$.
For $m\ge3$ we have $\Rop=P_{h,m}$. For $m=2$ the identity becomes
\[
 \mathcal R_{a,b,2}(f)=P_{h,2}(f)-2c(U_\lambda f)(T_ef)-(T_ef)^2.
\]
The last two terms are bounded by the inequalities for $\A$. Hence in
both cases Corollary~\ref{cor:pure} gives the necessary block bound on $h$.
The same identities prove sufficiency. Since
$b_{n+1}/b_n\to\lambda$ and $b_n\lambda^{-n}\to c$, the parameters are unique.
\end{proof}

On $H^2$ the condition $b\notin c_0$ alone does not suffice in any
degree. Take $a=0$ and let $b$ be the indicator of
$E=\{(m+1)^j:j\ge0\}$. Each sum of $m$ elements of $E$ determines
its summands up to permutation by uniqueness of the base-$(m+1)$
expansion. Cauchy--Schwarz on the at most $m!$ ordered representations
of each exponent gives
\[
 \nm{(T_b f)^m}_{H^2}^2\le m!\left(\sum_{k\in E}|\widehat f(k)|^2\right)^m .
\]
The defect is bounded, although $b$ cannot have the asserted rotational
form. For $m=2$ the condition $a\notin c_0$ alone is also insufficient.
Indeed, interchange $a$ and $b$ in this example and apply
Corollary~\ref{cor:pure}, since $\#(E\cap I_N)\le1$.

For a compact defect, a single symbol outside $c_0$ already forces
$b$ to be a scalar multiple of a rotation, even on $H^2$.

\begin{theorem}\label{th:twocomp}
Let $a,b\in\ell^\infty$ and suppose that at least one of $a,b$ does not
belong to $c_0$. Then $\Rop$ is compact on $\X$ if and only if there are
$c\ne0$ and $\lambda\in\T$ such that
\[
 b=c\chi_\lambda,\qquad D_m(a-c^m\chi_\lambda;N)\longrightarrow0.
\]
\end{theorem}
\begin{proof}
Assume compactness. Fix nonnegative integers $j_1,\ldots,j_{m-1}$ and put
$j=\sum_i j_i$. Applying Lemma~\ref{lem:pol} to their monomials and
$(n+1)^\gamma z^n$, as in Theorem~\ref{th:single}, gives
\begin{equation}\label{eq:slice}
 a_{n+j}-b_n\prod_{i=1}^{m-1}b_{j_i}\longrightarrow0.
\end{equation}
In particular $a_n-b_0^{m-1}b_n\to0$, so $b\notin c_0$. If $b_0=0$,
then $a\in c_0$. Choosing all $j_i$ equal to an index $k$ with $b_k\ne0$
in \eqref{eq:slice} would imply $b\in c_0$. Thus $b_0\ne0$.
Taking one index equal to $j$ and all the others zero yields
$b_{n+j}-(b_j/b_0)b_n\to0$ for every fixed $j$. At $j=1$, taking upper
limits of moduli shows that $\lambda=b_1/b_0$ has modulus one, since
$0<\limsup_n|b_n|<\infty$. Iteration gives
$b_{n+j}-\lambda^j b_n\to0$. Comparison now forces
$b_j=b_0\lambda^j$ for every $j$. With $c=b_0$, the defect is precisely
$P_{a-c^m\chi_\lambda,m}$. Corollary~\ref{cor:pure} proves both the
remaining necessity and the converse.
\end{proof}

\subsection{Cancellation between dilations}
When $a,b\in c_0$, the limits in \eqref{eq:slice} hold automatically.
The following family of dilations shows how the threshold for compactness
of the defect can differ from that for its two terms. For $j\ge1$ set
\[
 N_j=2^{4^j},\qquad \rho_j=e^{-1/N_j},\qquad
 \varepsilon_j=N_j^{-d},\qquad 0<d<s.
\]
For fixed $m\ge2$ define
\begin{equation}\label{eq:dilations}
 b_n=\sum_{j\ge1}\varepsilon_j\rho_j^n,\qquad
 a_n=\sum_{j\ge1}\varepsilon_j^m\rho_j^n .
\end{equation}
Both sequences are positive and tend to zero by dominated convergence.
We have the identity
\begin{equation}\label{eq:mixed}
 -\Rop(f)(z)=
 \sum_{\substack{i_1,\ldots,i_m\ge1\\\text{not all equal}}}
 \prod_{\nu=1}^m\big[\varepsilon_{i_\nu} f(\rho_{i_\nu}z)\big].
\end{equation}
The series converges absolutely and uniformly on compact subdiscs
since $\sum_j\varepsilon_j<\infty$. For polynomial inputs convergence is uniform on the closed disc.
In the expansion of $(T_bf)^m$, the terms with all indices equal
sum to $T_a(f^m)$.

\begin{theorem}\label{th:dilations}
For the symbols in \eqref{eq:dilations} put
$d_*=s(4m-7)/(4m-3)$. Then $\Rop$ is bounded on $\X$ if and only if
$d\ge d_*$, and compact if and only if $d>d_*$. Put $d_0=s(m-1)/m$.
For $d<d_0$ neither $T_a(f^m)$ nor $(T_bf)^m$ maps $\X$ into itself.
Both terms are bounded and noncompact at $d=d_0$ and compact for $d>d_0$.
In particular, cancellation gives a compact defect for $d_*<d<d_0$.
\end{theorem}
\begin{proof}
Put $t=s-d$ and $E=-d+(m-2+1/4)t$. Thus $E=0$ at $d=d_*$.
For the lower bound take
$w_j(z)=N_j^{\gamma-1/2}\sum_{k\in I_{N_j}}z^k$ and
$f_j=w_j+w_{j-1}$ for $j\ge2$. These inputs have uniformly bounded norms.
For $f=f_j$ all terms on the right of \eqref{eq:mixed} have nonnegative
coefficients. Since $\rho_i^k\ge e^{-2}$ on $I_{N_i}$, retaining just
the tuple $(j,\ldots,j,j-1)$ and evaluating at $1$ gives
\[
 | \Rop(f_j)(1)|\gtrsim
 N_j^{(m-1)t}N_{j-1}^t.
\]
The output is a polynomial of degree at most $2mN_j$, so
$\xnorm{\Rop(f_j)}\gtrsim N_j^{(m-1)t+t/4-s}=N_j^E$.
Its lowest frequency tends to infinity. This excludes boundedness for
$E>0$ and compactness for $E=0$.

Suppose $E\le0$. For polynomial inputs, positivity in \eqref{eq:mixed}
allows us to replace $\widehat f(k)$ by $u_k=|\widehat f(k)|$.
Group the terms by the dyadic block $I_N$ containing the largest
input frequency. Each group has spectrum in $[N,2mN)$, and the
constant term is a fixed multiple of $u_0^m$.

We may pair a largest frequency $k_m$ with a largest dilation index $j$.
Indeed, for $i\le j$ and $k_\nu\le k_m$,
$\rho_i^{k_m}\rho_j^{k_\nu}\le\rho_j^{k_m}\rho_i^{k_\nu}$.
This rearrangement costs at most a factor depending on $m$, since
it only permutes the indices. At least one other index is less than
$j$. Sum this index up to $j-1$, the other $m-2$ indices up to $j$,
and all frequencies other than $k_m$ over $[0,2N)$.

Cauchy--Schwarz and geometric summation give
\[
 \sum_{k<2N}u_k\rho_i^k\lesssim \xnorm f\min(N,N_i)^s,\qquad
 \sum_{i\le j}N_i^{-d}\min(N,N_i)^s\lesssim\min(N,N_j)^t.
\]
For the first estimate use
$\sum_{k<2N}(k+1)^{2\gamma}e^{-2k/N_i}\lesssim\min(N,N_i)^{2s}$.
For the second split the sum at $N_i=N$, using $t,d>0$.
With $k_m\in I_N$ the weight at the output
frequency is at most $(k_m+1)^{-\gamma}$. Young's convolution inequality,
using $\ell^2$ for this factor and $\ell^1$ for the others, bounds the
norm of the group by
$C_m\xnorm{\Pi_{I_N}f}\xnorm f^{m-1} S(N)$, where
\[
 S(N)=\sum_{j\ge2}e^{-N/N_j}N_j^{-d}
        \min(N,N_j)^{(m-2)t}\min(N,N_{j-1})^t.
\]
Each summand is at most $e^{-N/N_j}N_j^E$. For $E<0$, dominated
convergence gives $S(N)\to0$ since $\sum_j N_j^E<\infty$.
For $E=0$, the terms with $N_j<N$ sum to at most
$\sum_{k\ge0}e^{-2^k}$, and at most two indices satisfy
$N_{j-1}\le N\le N_j$. When $N<N_{j-1}$ each term is at most
$(N/N_{j-1})^t$, again a summable geometric bound.
Thus $\sup_N S(N)<\infty$ in both cases.

The intervals $[N,2mN)$ have bounded overlap. Squaring the group
estimates and summing gives $\xnorm{\Rop(f)}\lesssim\xnorm f^m$ and,
for dyadic $M$,
\[
 \xnorm{\Pi_{[2mM,\infty)}\Rop(f)}
 \lesssim \xnorm f^m\sup_{N>M} S(N).
\]
Taylor truncation and Fatou's lemma extend both estimates to $\X$.
The tail bound gives compactness for $E<0$.

For $d<d_0$ take $f=\sum_{j\ge1}w_j/j$.
Disjoint spectra give $f\in\X$. All its coefficients are nonnegative.
On $[mN_j,2mN_j)$ the $j$th dilation gives $a_n\ge e^{-2m}N_j^{-md}$.
Since $w_j(1)=N_j^s$, the polynomial degree estimate yields
\[
 \xnorm{\Pi_{[mN_j,2mN_j)}T_a(f^m)}
 \ge j^{-m}\xnorm{T_a(w_j^m)}
 \gtrsim j^{-m}N_j^{s(m-1)-md}.
\]
The right side tends to infinity, and $(T_b f)^m$ dominates $T_a(f^m)$
coefficientwise by \eqref{eq:mixed}.

For $n\in I_{N_j}$ we have $a_n\ge e^{-2}N_j^{-md}$, so
$D_m(a;N_j)\gtrsim N_j^{s(m-1)-md}$.
Put $p=md$. For $n\ge1$,
$a_n=n^{-p}\sum_i (n/N_i)^p e^{-n/N_i}\lesssim_p n^{-p}$.
Indeed $x^pe^{-x}\lesssim_p x^{-1}$ for $x\ge1$, and for $x<1$ the
bound $x^p$ suffices. The two sums are bounded by geometric series.
Thus $D_m(a;N)\lesssim N^{s(m-1)-md}$. For $d\ge d_0$
the difference is compact since $d_0-d_*=3s/[m(4m-3)]>0$. The block upper and lower
bounds give the assertions for $P_{a,m}$ by Corollary~\ref{cor:pure}.
They carry over to $f\mapsto(T_bf)^m$ by compactness of the difference.
\end{proof}

\begin{example}\label{ex:two}
For $m=2$ we have $d_*=s/5$. Taking $d=s/3$ gives the nonzero compact map
\[
 \mathcal R_{a,b,2}(f)(z)=
 -2\sum_{i<j}\varepsilon_i\varepsilon_j f(\rho_i z)f(\rho_j z).
\]
Its value at the input $1$ is strictly negative. At $d=s/5$ the difference
is bounded and noncompact, although both coefficient multipliers are
compact linear operators on $\X$ in either example.
\end{example}

\subsection{A criterion for arbitrary pairs}

In view of Theorem~\ref{th:dilations}, separate bounds on the two
terms of $\Rop$ would be too restrictive. We fix $b$ and determine $a$.

For $b\in\ell^\infty$ put $u_k=(k+1)^{2\gamma}$ and define
\[
 U_n=\sum_{k_1+\cdots+k_m=n}\prod_{i=1}^m u_{k_i},\qquad
 c_n=\frac1{U_n}\sum_{k_1+\cdots+k_m=n}\prod_{i=1}^m (u_{k_i}b_{k_i}).
\]
For $m=2$, $c_{j+k}$ is the $(j,k)$ entry of the weighted Hankel
projection of $(b_jb_k)$ with weights $u_ju_k/U_{j+k}$
\cite[(6)--(7)]{BM}. When $\gamma=0$ this reduces to ordinary
antidiagonal averaging \cite{Peller}. The sums are finite even if
the matrix does not define a bounded operator.
For every $m$, $\nm c_\infty\le\nm b_\infty^m$, and $b\in c_0$
implies $c\in c_0$ since $\max_i k_i\ge n/m$.

Moving a power of $z$ from one input to another preserves their product.
For $h\ge1$ define
\[
 \mathcal B_h(f_1,\ldots,f_m)=
 \big[T_b(z^hf_1)T_bf_2-T_bf_1\,T_b(z^hf_2)\big]
 \prod_{i=3}^m T_bf_i,
\]
and put $E_N(b)=N^{-1}\sum_{h=1}^{2N-1}\nm{\Pi_{I_N}\mathcal B_h}$.
The empty product is one. Each supremum over $\xnorm{f_i}\le1$
uses only the first $2N$ coefficients of each input, even if
$\mathcal B_h$ does not take values in $\X$.

For a Banach algebra with a bounded left approximate identity,
\cite[Proposition~2.1(ii)]{AEGV} estimates the distance of a scalar
bilinear form $B$ to the forms $\varphi(xy)$ by testing
$B(xy,z)-B(x,yz)$. Here $\X$ is not an algebra. We use only the
shifts by monomials, and the estimates are uniform in the output block.

\begin{theorem}\label{th:average}
Let $a,b\in\ell^\infty$ and $m\ge2$. Then
\[
 \nm{\Rop}\approx |a_0-b_0^m|+
 \sup_N\big(D_m(a-c;N)+E_N(b)\big).
\]
Here the supremum norm on the closed unit ball may be infinite.
By Theorem~\ref{th:auto} and Lemma~\ref{lem:pol}, finiteness is
equivalent to inclusion and to continuity as a self-map of $\X$.
When the norm is finite, the distance to the compact $m$-homogeneous
polynomials satisfies
\[
 \ess{\Rop}\approx\limsup_{N\to\infty}\big(D_m(a-c;N)+E_N(b)\big).
\]
In particular, compactness is equivalent to both block quantities
tending to zero. The comparison constants depend only on $m$ and $\gamma$.
\end{theorem}

\begin{proof}
On each block we shall prove
\begin{equation}\label{eq:comparison}
 \nm{\Pi_{I_N}\Lop}\approx D_m(a-c;N)+E_N(b).
\end{equation}
For $n\in I_N$ one has $U_n\approx N^{2sm-1}$. For the upper bound
count the tuples and bound each $u_{k_i}$ by $(2N)^{2\gamma}$.
For the lower bound take $n/(2m)\le k_i\le n/m$ for $i<m$ and let
$k_m$ absorb the remainder, adjusting constants for small $N$.
The polynomial $p_N(z)=N^{-s}\sum_{k<2N}u_kz^k$ satisfies $\xnorm{p_N}\approx1$ and
\[
 [z^n]\Lop(p_N,\ldots,p_N)=N^{-ms}U_n(a_n-c_n)
 \qquad(n\in I_N).
\]
Since $ms-1-\gamma=\beta_m$, this bounds $D_m(a-c;N)$ by a constant
times the left side of \eqref{eq:comparison}. Subtracting the values
of $\Lop$ with the shift $z^h$ on the first and second inputs cancels
the term involving $a$. Contractivity of the shifts gives
$\nm{\Pi_{I_N}\mathcal B_h}\le2\nm{\Pi_{I_N}\Lop}$.

For the reverse inequality, Cauchy--Schwarz on two factors and
summation in $\ell^1$ on the others give, for $n\in I_N$,
\[
 |[z^n](f_1\cdots f_m)|\lesssim
 N^{m\gamma+(m-2)/2}\prod_i\xnorm{f_i}.
\]
Indeed, the first $2N$ coefficients of $f_i$ have $\ell^2$ norm at
most $(2N)^\gamma\xnorm{f_i}$. Multiplying by $(a_n-c_n)(n+1)^{-\gamma}$
and taking the block $\ell^2$ norm gives the required bound for
$a-c$. It remains to estimate $\mathcal L_{c,b,m}$. For $n\in I_N$ its
$n$th coefficient is
\[
 \frac1{U_n}
 \sum_{\sum_i k_i=\sum_i l_i=n}
 \left(\prod_i b_{l_i}-\prod_i b_{k_i}\right)
 \prod_i (u_{l_i}\widehat f_i(k_i)).
\]
Group the summands by $d_i=l_i-k_i$, so $\sum_i d_i=0$ and
$|d_i|<2N$. For fixed $d$, first transfer $-d_i$ units from coordinate
$i$ to coordinate $1$ whenever $i>1$ and $d_i<0$. Then transfer $d_i$
units from $1$ to $i$ whenever $i>1$ and $d_i>0$. In each pass take
the indices in increasing order. The first coordinate increases before
it decreases, so every intermediate coordinate is at least
$\min(k_i,l_i)$ (Figure~\ref{fig:path}). Telescope the difference
of products along this path.

\begin{figure}[htbp]
\centering
\begin{tikzpicture}[x=9.8mm,y=4.55mm,>=Latex,font=\small,
  point/.style={circle,draw=black,fill=white,line width=.8pt,
                inner sep=0pt,minimum size=5pt}]
 \fill[black!5] (0,0)--(9,0)--(0,9)--cycle;
 \foreach \j in {0,...,9}{
   \pgfmathtruncatemacro{\last}{9-\j}
   \foreach \k in {0,...,\last}
     \fill[black!32] (\k,\j) circle[radius=.75pt];
 }
 \draw[thin,black!60] (0,9)--(9,0);
 \draw[->] (0,0)--(9.65,0) node[right] {$k_2$};
 \draw[->] (0,0)--(0,9.9) node[above] {$k_3$};
 \node[below left] at (0,0) {$0$};
 \foreach \j in {2,6,9}
    \draw (\j,0)--++(0,-.16) node[below] {$\j$};
 \foreach \j in {2,5,9}
    \draw (0,\j)--++(-.08,0) node[left] {$\j$};
 \node[anchor=west] at (3.8,8.3) {$k_1=9-k_2-k_3$};
 \draw[->,densely dashed,black!70,semithick,shorten >=3pt] (6,2)--(6,5);
 \draw[black!75,thick] (5.90,4.78)--(6.10,5.22) (5.90,5.22)--(6.10,4.78);
 \node[right=3pt] at (6,5) {$(-2,6,5)$};
 \draw[->,transfer,line width=1.25pt,shorten >=3pt] (6,2)--(2,2)
    node[midway,above,fill=black!5,inner sep=1.2pt] {$h=4$};
 \draw[->,transfer,line width=1.25pt,shorten >=3pt] (2,2)--(2,5)
    node[midway,right=3pt,fill=black!5,inner sep=1pt] {$h=3$};
 \node[point,fill=transfer,draw=transfer] at (6,2) {};
 \node[below=3pt,fill=black!5,inner sep=1pt] at (6,2) {$(1,6,2)$};
 \node[point] at (2,2) {};
 \node[below=3pt,fill=black!5,inner sep=1pt] at (2,2) {$(5,2,2)$};
 \node[point,fill=transfer,draw=transfer] at (2,5) {};
 \node[above=3pt,fill=black!5,inner sep=1pt] at (2,5) {$(2,2,5)$};
\end{tikzpicture}
\caption{For $m=3$, $n=9$, the admissible pairs $(k_2,k_3)$ are the
lattice points in the closed triangle. Taking the dashed step first
gives $k_1=-2$.}\label{fig:path}
\end{figure}
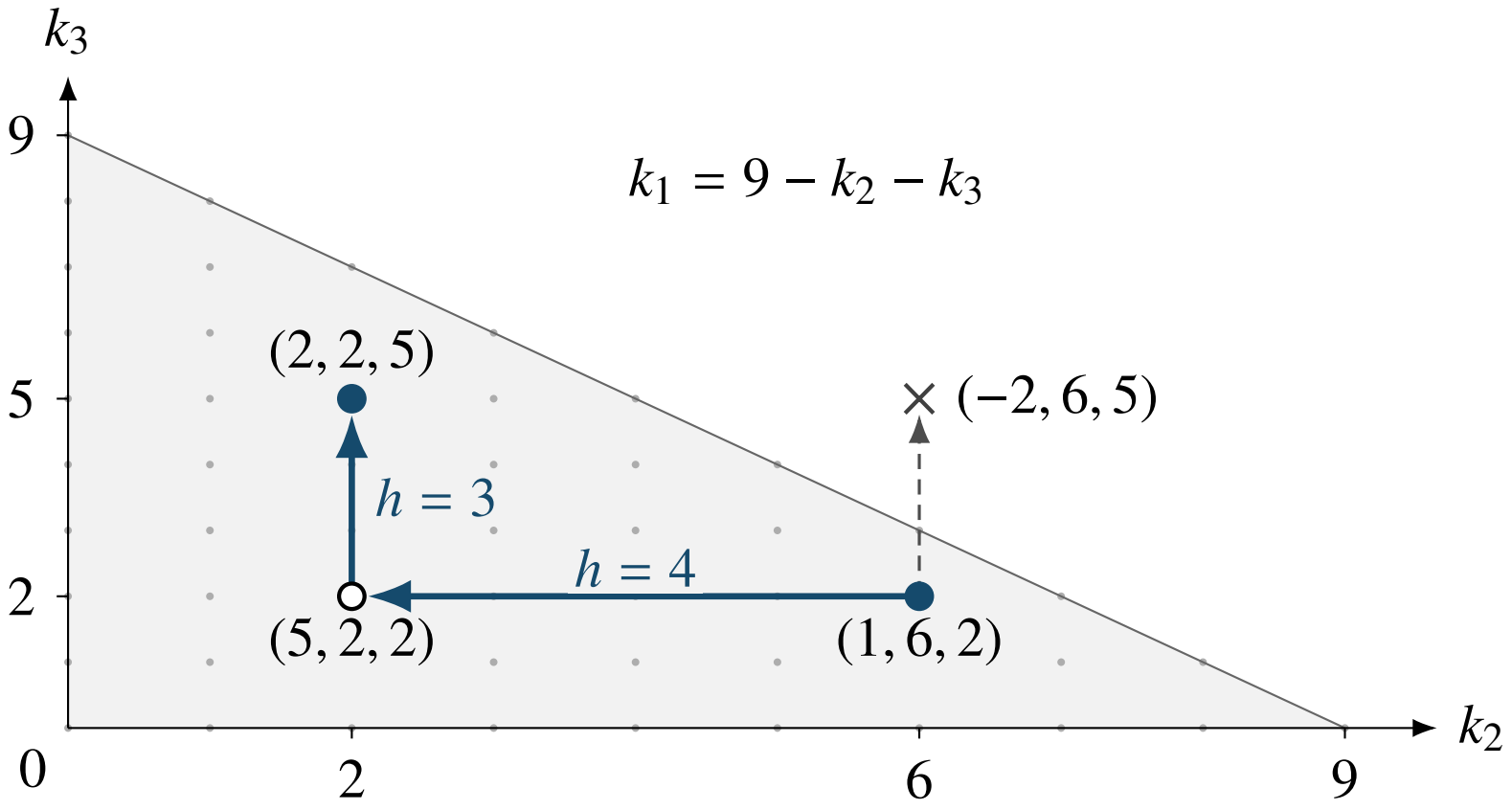

Consider one step of size $h=|d_i|$. Write $t_j$ for the smaller of
the two frequencies at coordinate $j$ before and after this step.
Since the order was fixed by $d$, the offset $t_j-k_j$ is independent
of $k$. The bound $t_j\ge\min(k_j,l_j)$ holds for every choice of
$k_j,l_j=k_j+d_j$ in $[0,2N)$, even before imposing the sum constraint.
We may therefore define each $g_j$ separately by
\[
 \widehat g_j(t_j)=u_{l_j}\widehat f_j(k_j)
 \quad(l_j=k_j+d_j,\ 0\le k_j,l_j<2N),
\]
with other coefficients zero. The translation $k_j\mapsto t_j$ is
injective. Moreover,
\[
 u_{l_j}^2\,\frac{u_{k_j}}{u_{t_j}}
 \le u_{l_j}\max(u_{k_j},u_{l_j})\le(2N)^{4\gamma},
 \qquad \xnorm{g_j}\le(2N)^{2\gamma}\xnorm{f_j}.
\]
Put the receiving coordinate first and the donating coordinate
second. Before division by $U_n$, the contribution of this step
on $I_N$ is $\Pi_{I_N}\mathcal B_h$ evaluated on the reordered inputs.
Indeed, $\sum t_j+h=\sum k_j$ and the two shifted products give the
two successive terms of the telescoping sum. Conversely, any tuple in these inputs contributing to $I_N$ recovers
a unique pair $k,l$ with $l-k=d$ and $\sum k_j=\sum l_j\in I_N$.
Since $(2N)^{2m\gamma}/U_n\lesssim N^{1-m}$, the norm after division is at most
\[
 C N^{1-m}\nm{\Pi_{I_N}\mathcal B_h}\prod_j\xnorm{f_j}.
\]
For fixed $i>1$ and $h$, there are at most $2(4N)^{m-2}$ shift vectors
since $d_1$ is determined by the others. Summing proves
\eqref{eq:comparison}.

Taking $a=c$ in \eqref{eq:comparison} and using the shift bound
above also gives $E_N(b)\approx\max_{1\le h<2N}\nm{\Pi_{I_N}\mathcal B_h}$.

We sum the local estimates using finite overlap for multilinear convolution
(cf.~\cite[Section~3]{Tao}). An output in $I_N$ requires at least one
input frequency in $[N/m,2N)$. Group tuples by the first such input.
This restricts that input to $[N/m,2N)$, earlier inputs to $[0,N/m)$
and later inputs to $[0,2N)$. Consequently
\[
 \xnorm{\Pi_{I_N}\Lop(f_1,\ldots,f_m)}
 \le\nm{\Pi_{I_N}\Lop}
 \sum_{i=1}^m\xnorm{\Pi_{[N/m,2N)}f_i}\prod_{j\ne i}\xnorm{f_j}.
\]
The intervals $[N/m,2N)$ have bounded overlap. Squaring and summing
over $N\ge N_0$ and using polarization for the opposite bound gives
\[
 \nm{\Pi_{[N_0,\infty)}\Rop}\approx
 \sup_{N\ge N_0}\nm{\Pi_{I_N}\Lop}
\]
for every dyadic $N_0$. The calculation is valid first for finite
output sums and then by monotone convergence. Taking $N_0=1$ and
including the constant term proves the norm estimate.

Taking $N_0\to\infty$ gives the essential norm estimate by
\eqref{eq:tailnorm}. If both block quantities tend to zero, they
are bounded, so the same argument gives compactness.
\end{proof}

The zeroth entry of $c$ is $b_0^m$, so Theorem~\ref{th:average} gives
$\nm{\mathcal R_{c,b,m}}\approx\inf_{a\in\ell^\infty}\nm{\Rop}$. If a bounded
defect exists, the same comparison holds for essential norms, with
the infimum over all $a$ for which $\Rop$ is bounded.

The average need not attain the infimum. On $H^2$ take $m=2$,
$b=(1,0,t,0,\ldots)$ and $t=1/4$. Since $c_2=2t/3$, testing $z$
gives $\nm{\mathcal R_{c,b,2}}\ge2t/3$. For $a=(1,0,t/2,0,\ldots)$,
writing $f_k=\widehat f(k)$, we have
\[
 \mathcal R_{a,b,2}(f)=\tfrac t2(f_1^2-2f_0f_2)z^2-t^2 f_2^2 z^4 .
\]
Thus $\nm{\mathcal R_{a,b,2}}\le t\sqrt{1/4+t^2}<2t/3$.

\begin{corollary}\label{cor:average}
Fix $b\in c_0$. There is an $a\in c_0$ for which $\Rop$ is bounded
if and only if $\sup_N E_N(b)<\infty$. In that case all such symbols
are precisely
\[
 c+\{e\in c_0:\sup_N D_m(e;N)<\infty\}.
\]
There is a compact defect if and only if $E_N(b)\to0$, and then
the corresponding set is $c+\{e\in c_0:D_m(e;N)\to0\}$.

More generally, for any $b\in\ell^\infty$ put $M_N=(N^{-1}\sum_{k\in I_N}|b_k|^2)^{1/2}$. Then
\[
 N^{s(m-1)} M_N^{m-1}\max_{1\le h\le N}
 \inf_{\xi\in\mathbb C}
 \left(\frac1N\sum_{k\in I_N}|b_{k+h}-\xi b_k|^2\right)^{1/2}
 \lesssim\max_{N\le L\le(2m+1)N}E_L(b),
\]
where $L$ is dyadic.
\end{corollary}
\begin{proof}
The assertions on the symbols follow from Theorem~\ref{th:average}
and $c\in c_0$. Suppose $M_N>0$. Fix $h$ and let $v$ be the residual
of the orthogonal projection of $(b_{k+h})_{k\in I_N}$ onto the span
of $b|_{I_N}$. We may assume $v\ne0$. On $I_N$ take
\[
 \widehat f_1(k)=N^\gamma\overline{v_k}/\nm v_2,\qquad
 \widehat f_i(k)=N^\gamma\overline{b_k}/(\sqrt N M_N)
 \quad(2\le i\le m),
\]
with all other coefficients zero. These inputs have norm at most one.
Since $T_b f_1(1)=0$, the value of $\mathcal B_h$ at $1$ is
$N^{m\gamma}\nm v_2(\sqrt N M_N)^{m-1}$. Its spectrum lies in
$[mN,(2m+1)N)$. By \eqref{eq:comparison} with $a=c$ and the shift
estimate in its proof, $\nm{\Pi_{I_L}\mathcal B_h}\lesssim E_L(b)$.
The polynomial degree estimate of Section~\ref{sec:prelim} now bounds
this value by $C N^s\max_{N\le L\le(2m+1)N}E_L(b)$. Rearranging gives
the claim.
\end{proof}

Thus on blocks where $N^{s(m-1)}M_N^m\to\infty$, boundedness forces
each translate with $1\le h\le N$ to be approximable by a scalar
multiple of the original block, with error $o(\sqrt N M_N)$ uniformly
in $h$.

\subsection{Finite coefficient tests and counterexamples}

We can replace each supremum in $E_N(b)$ by a finite sum, up to a
factor independent of $N$ and $h$. Put $q=2N$ and take $m+1$ vectors
$x_i=(x_{i,0},\ldots,x_{i,q-1})\in\mathbb C^q$. Set
\[
 f_i(z)=\sum_{k<q}\sqrt{u_k}\,x_{i,k}z^k,\qquad
 G(x_1,\ldots,x_{m+1})=
 \sum_{n\in I_N}\frac{x_{m+1,n}}{\sqrt{u_n}}
 [z^n]\mathcal B_h(f_1,\ldots,f_m).
\]
For $n=h+\sum_{i=1}^m k_i\in I_N$ the coefficient of
$x_{m+1,n}\prod_{i=1}^m x_{i,k_i}$ in $G$ is
\[
 \left(\frac{\prod_i u_{k_i}}{u_n}\right)^{1/2}
 (b_{k_1+h}b_{k_2}-b_{k_1}b_{k_2+h})\prod_{i=3}^m b_{k_i}.
\]
Write $G^q=\sum_\nu g_\nu\prod_{i=1}^{m+1}x_i^{\nu_i}$, where each
multi-index has length $q$ and $|\nu_i|=q$.

\begin{proposition}\label{prop:finite}
With $\nu_i!$ the product of the coordinate factorials, let
\[
 F=\left(\sum_\nu |g_\nu|^2
       \prod_{i=1}^{m+1}\frac{(q-1)!\,\nu_i!}{(2q-1)!}
       \right)^{1/(2q)}.
\]
Then $F\le\nm{\Pi_{I_N}\mathcal B_h}\le 2^{m+1}F$.
\end{proposition}
\begin{proof}
By duality the middle quantity is the supremum of $|G|$ on the product
of the complex unit spheres. On one sphere with normalized surface
measure, different monomials are orthogonal by coordinate rotations,
and $\int|x^\nu|^2=(q-1)!\nu!/(2q-1)!$ for $|\nu|=q$.
This follows by integrating $|x^\nu|^2e^{-\nm x_2^2}$ on $\mathbb C^q$
first by coordinates and then in polar coordinates. The integral is
$\pi^q\nu!$ and the radial moment is $\Gamma(2q)/\Gamma(q)$.
Thus $F^{2q}$ is the integral of $|G|^{2q}$, proving the first bound.
For the other, Cauchy--Schwarz in the expansion of $G^q$ and
the multinomial formula give
\[
 |G|^{2q}\le F^{2q}\binom{2q-1}{q}^{m+1}
\]
on the same product of spheres. The result follows since
$\binom{2q-1}{q}\le4^q$.
\end{proof}

The next three examples explain the roles of the shift length,
the phases of the coefficients and the distribution of the support.

\begin{example}\label{ex:fixedshift}
On $H^2$ take $m=2$ and $b_k=(k+1)^{-d}$ with $0<d<1/4$.
Every $\mathcal B_h$ is compact, but no $a$ gives a bounded defect.
In fact, for fixed $h$ the sequence $e_k=b_{k+h}-b_k$ belongs to
$\ell^2$, and
\[
 \mathcal B_h(f,g)=z^h\big[(T_ef)T_bg-T_bf(T_eg)\big].
\]
Here $T_e:H^2\to\A$ and $T_b:H^2\to H^2$ are compact. In Corollary~\ref{cor:average} take $h=N$. The normalized
$\ell^2$ distance is comparable to $N^{-d}$.
Indeed, after multiplication by $N^d$ it converges by Riemann sums
to the positive $L^2[1,2]$ distance of $(x+1)^{-d}$ from the span
of $x^{-d}$, as is seen from the two norms and the inner product.
Since $M_N\approx N^{-d}$, the left side is at least a constant times $N^{1/2-2d}$.
Thus $E_N(b)$ is unbounded even though $a=c$ would make the first
block quantity vanish.
\end{example}

\begin{example}\label{ex:twophase}
For every $m\ge2$ and $\gamma\ge0$, let $a,b$ be as in
\eqref{eq:dilations}, with
$\max\{d_*,(m-1)\gamma/m\}<d<d_0$. Replace $b$ by
$\widetilde b$ given by $\widetilde b_{2k}=b_{2k}$ and
$\widetilde b_{2k+1}=i b_{2k+1}$. The original defect is compact
by Theorem~\ref{th:dilations}. For $\widetilde b$ no outer symbol
gives a bounded defect.

Indeed, take $N=N_j$ and test $\mathcal B_1$ for $\widetilde b$
on polynomials with coefficients $N^{\gamma-1/2}$ on the even
indices of $I_N$ for every input except the second, which uses
the odd indices. All other coefficients are zero. These polynomials
have bounded norms. For even $k$ and odd $l$ in $I_N$,
\[
 \widetilde b_{k+1}\widetilde b_l-\widetilde b_k\widetilde b_{l+1}
 =-b_{k+1}b_l-b_k b_{l+1}.
\]
Each $b_k$ on $[N,2N]$ is at least $e^{-2}N^{-d}$. All contributions
have the same sign, so the modulus at $1$ is at least a constant
times $N^{m(s-d)}$. The degree bound gives a norm of at least
$C N^{s(m-1)-md}\to\infty$. This contradicts the shift estimate
for any bounded defect.

For the pair $(a,\widetilde b)$ even testing all tuples of normalized
monomials misses this failure.
Indeed $a_n\lesssim(n+1)^{-md}$ and $b_n\lesssim(n+1)^{-d}$ by the
geometric sum estimate in Theorem~\ref{th:dilations}. For $n=\sum k_i$
the first term on such a tuple has norm at most
$C(n+1)^{(m-1)\gamma-md}$. The second term has the same bound if
$d<\gamma$, and is $O((n+1)^{-d})$ otherwise, using
$\max_i k_i\ge n/m$. Both bounds tend to zero.
\end{example}

\begin{example}\label{ex:thin}
Even with $a=c$, the left side of the translation estimate
in Corollary~\ref{cor:average} may tend to zero for an unbounded defect. Take $N_j=2^{4^j}$, $L_j=\sqrt{N_j}$ and choose $d>0$ by
$md=(m-1)(\gamma+1/4)-1/8$. Set $b_k=N_j^{-d}$ on
$[N_j,N_j+L_j)$ and zero elsewhere. Take $a=c$, so $a,b\in c_0$.
The left side vanishes unless $N=N_j$, in which case $M_N=N^{-1/4-d}$, and taking
$\xi=0$ bounds the left side by $N^{s(m-1)}M_N^m=N^{-1/8}$
since $[N,3N)$ meets only this one interval of the support.

To see unboundedness, write $N=N_j$ and $L=L_j$.
For large $j$ and $mN\le n<m(N+L)$, every nonzero product in the
numerator of $c_n$ uses only indices in $[N,N+L)$. Indeed, a later
interval exceeds the total, while an earlier index is $o(N)$ and
the remaining $m-1$ indices sum to at most $(m-1)(N+L)$. Counting
at most $L^{m-1}$ tuples gives
$|c_n|\lesssim (L/N)^{m-1}N^{-md}=o(N^{-md})$.
Now $f=N^\gamma L^{-1/2}\sum_{N\le k<N+L}z^k$ has norm comparable
to one. Since $T_b f=N^{-d}f$, we obtain
\[
 \xnorm{\Rop(f)}\gtrsim N^{-md}\xnorm{f^m}
 \gtrsim N^{-md+(m-1)\gamma}L^{(m-1)/2}=N^{1/8}.
\]
The second inequality follows by applying Cauchy--Schwarz to the
at most $mL$ coefficients whose sum is $f(1)^m$.
\end{example}

\section{Entire superposition and coefficient multiplication}\label{sec:entire}

Let $a\in\ell^\infty$ and let $\Phi(w)=\sum_{m\ge0}c_mw^m$ be entire.
For $m\ge2$ the homogeneous terms of $\Nop$ and $\Cop$ are $c_mP_{a,m}$
and $c_mQ_{a,m}$, respectively. If we assume only that the map takes values in $\X$, Baire's
theorem gives a bound on a ball whose centre $p$ need not be zero. By rotating
both the scalar parameter and the disc variable we retain only $p(0)$
in the estimates below.

\begin{lemma}\label{lem:project}
Let $Y$ be either $\X$ or $\Xo$, let $\epsilon\in\{0,1\}$, and put
$F(f)=\Nop(f)-\epsilon\,\Phi\circ(T_af)$. If $F(Y)\subset\X$, there
are $p\in Y$, $r>0$ and $M<\infty$ such that, with $u=p(0)$ and
$d_m(w)=\Phi^{(m)}(w)/m!$,
\[
 r^m\xnorm{d_m(u)P_{a,m}(g)-\epsilon d_m(a_0u)(T_ag)^m}\le M
 \qquad(g\in Y,\ \xnorm g\le1,\ m\ge2).
\]
If $Y=\X$ and $\Phi^{(3)}\not\equiv0$, the centre $p$ can be chosen with
$d_3(u)\ne0$.
\end{lemma}
\begin{proof}
Each Taylor coefficient of $F(f)$ is a continuous function of finitely
many coefficients of $f$. The closed sets
$\{f\in Y:\sup_l\xnorm{\Pi_{\le l}F(f)}\le j\}$, $j\ge1$, cover $Y$.
Baire's theorem gives a closed ball of positive radius in one of them.
If $Y=\X$, we can move its centre by a sufficiently small constant and
shrink the radius to avoid the zeros of $d_3$ whenever $d_3\not\equiv0$.
Denote the resulting ball by $p+r\B_Y$ and the bound by $M$, where
$\B_Y$ is the closed unit ball of $Y$.

For $\xnorm g\le1$ in $Y$ consider the $n$th coefficient of
$F(p+r e^{i\theta}g(e^{it}\,\cdot))$. Taking its $m$th Fourier coefficient
in $\theta$ replaces the two compositions by their $m$th Taylor terms
at $p(z)$ and $T_ap(z)$, respectively. Rotation commutes with $T_a$.
In the $n$th Fourier coefficient in $t$, the rotated product must
supply the full power $z^n$. Thus only the constant coefficients of
$d_m(p)$ and $d_m(T_ap)$ remain. The joint coefficient at $(m,n)$ is
\[
 r^m[z^n]\big\{d_m(u)P_{a,m}(g)
             -\epsilon d_m(a_0u)(T_ag)^m\big\}.
\]
These scalar expansions are valid uniformly on compact subdiscs.
By Cauchy--Schwarz the squared modulus of this coefficient is at
most the normalized integral of $|[z^n]F(p+r e^{i\theta}g(e^{it}\,\cdot))|^2$.
Multiply by $(n+1)^{-2\gamma}$ and sum over $0\le n\le l$. The sum is
bounded by $M^2$ independently of $l$.
\end{proof}

\subsection{Joint conditions on the symbols}
Put $\mathcal I_\Phi=\{m\ge2:c_m\ne0\}$ and define
\[
 L_{\Phi,a}=\limsup_{m\to\infty} (|c_m|B_m(a))^{1/m},
\]
where we take the term to be zero when $m\notin\mathcal I_\Phi$.

\Needspace{9\baselineskip}
\begin{theorem}\label{th:entire}
The following statements hold for $\Nop$.
\begin{itemize}
\item[\rm (i)] It maps $\X$ into itself if and only if $B_m(a)<\infty$
for all $m\in\mathcal I_\Phi$ and $L_{\Phi,a}<\infty$. In this case
it is continuous.
\item[\rm (ii)] It is bounded if and only if $B_m(a)<\infty$ for all
$m\in\mathcal I_\Phi$ and $L_{\Phi,a}=0$.
\item[\rm (iii)] It is compact if and only if it is bounded,
$D_m(a;N)\to0$ for every $m\in\mathcal I_\Phi$, and $a_n\to0$ whenever
$c_1\ne0$. For transcendental $\Phi$, boundedness implies compactness.
\end{itemize}
\end{theorem}
\begin{proof}
(i) Assume the inclusion and apply Lemma~\ref{lem:project} with
$Y=\Xo$ and $\epsilon=0$. Now $u=0$, so
$r^m|c_m|M_m^0(a)\le M$ for $m\in\mathcal I_\Phi$. By \eqref{eq:degree},
\[
 |c_m|B_m(a)\le |c_m|\nm a_\infty+M(C/r)^m .
\]
This proves necessity.

Conversely, choose $A\ge1$ such that $|c_m|B_m(a)\le A^m$ for all
$m\in\mathcal I_\Phi$. Fix $f_0\in\X$ and choose $\eta>0$ with
$CA\eta<1$, where $C$ is as in \eqref{eq:tail}. Since
$V_L(f_0)\to0$ and $|V_L(f)-V_L(f_0)|\lesssim\xnorm{f-f_0}$
uniformly in $L$, there are $K\ge1$ and a bounded neighbourhood $U$
of $f_0$ such that $\sup_{L\ge K}V_L(f)\le\eta$ on $U$. Write
$R=\sup_{f\in U}\xnorm f$. By \eqref{eq:tail} and \eqref{eq:low},
\[
 |c_m|\xnorm{P_{a,m}(f)}
 \le (CA)^m R^2\eta^{m-2}+|c_m|\nm a_\infty(C_KR)^m
 \qquad (f\in U,\ m\in\mathcal I_\Phi).
\]
The bounds are summable since $CA\eta<1$ and $\Phi$ is entire. Thus
\begin{equation}\label{eq:series}
 \Nop(f)=a_0c_0+c_1T_af+\sum_{m\in\mathcal I_\Phi}c_mP_{a,m}(f)
\end{equation}
converges locally uniformly in the norm of $\X$. Equality follows by
comparing Taylor coefficients in $\HH(\D)$. This also proves continuity.

(ii) Let $\Nop$ be bounded and write $K_R=\sup_{\xnorm f\le R}
\xnorm{\Nop(f)}$. For $\xnorm g\le1$, the $m$th Fourier coefficient
of $\Nop(R e^{i\theta}g)$ in $\theta$ equals $R^mc_m P_{a,m}(g)$ for
$m\ge2$. It follows that $R^m|c_m|M_m(a)\le K_R$.
By \eqref{eq:degree}, $L_{\Phi,a}\le C/R$ for every $R>0$.
Conversely, if $L_{\Phi,a}=0$ and $B_m(a)<\infty$ for $m\in\mathcal I_\Phi$,
\eqref{eq:degree} and the root test give uniform absolute convergence
of \eqref{eq:series} on every bounded ball.

(iii) Apply the same Fourier projection after $\Pi_{>l}$. If $\Nop$ is
compact, the uniform tail bound on the unit ball tends to zero and hence
so do the tails of each nonzero term in \eqref{eq:series}. Apply
Corollary~\ref{cor:pure} to the nonlinear terms. For the linear term
use $\nm{\Pi_{>l}T_a}=\sup_{n>l}|a_n|$. Conversely, the hypotheses make
every term compact, and the uniform convergence on bounded balls gives
compactness. If $\Phi$ is transcendental, for each $m\in\mathcal I_\Phi$
we may choose $k\in\mathcal I_\Phi$ with $k>m$. Then
$D_m(a;N)=N^{-s(k-m)}D_k(a;N)\to0$. The bound on any $D_k$ with $k\ge3$
also gives $a_n\to0$.
\end{proof}

\Needspace{10\baselineskip}
\subsection{Interchanging the multiplier and superposition}
If $\Phi^{(3)}\equiv0$, then $\Cop=(a_0-1)c_0+c_2Q_{a,2}$.
Otherwise the exceptional symbols depend on the powers occurring in $\Phi$.

\begin{theorem}\label{th:commute}
Let $\Phi^{(3)}\not\equiv0$. Then $\Cop$ and $\Nop$ satisfy the same
criteria for inclusion in $\X$, boundedness and compactness, except when
\begin{equation}\label{eq:exact}
 a=c\chi_\lambda,\qquad \lambda\in\T,\qquad
 c^{j-1}=1\quad\text{for every }j\in\mathcal I_\Phi .
\end{equation}
In case \eqref{eq:exact}, $\Cop$ is the constant $(c-1)c_0$ and
$\Nop$ fails to map $\X$ into itself. Inclusion implies continuity for $\Cop$.
\end{theorem}
\begin{proof}
If $\sup_N D_3(a;N)<\infty$, then $T_a:\X\to\A$ is compact by
Lemma~\ref{lem:second}. The map $g\mapsto\Phi\circ g$ is continuous on
$\A$ by its absolutely convergent power series on every bounded ball.
Thus $f\mapsto\Phi\circ(T_af)$ is compact into $\X$ and the three
comparisons follow. If $\Nop$ maps into $\X$, Theorem~\ref{th:entire}
gives this bound on $D_3$ from any $j\in\mathcal I_\Phi$ with $j\ge3$.

Suppose now that $\Cop$ maps into $\X$ and the third-degree blocks are
unbounded. Use Lemma~\ref{lem:project} on $\X$ with $\epsilon=1$ and
$d_3(u)\ne0$. If $d_3(a_0u)=0$, then $P_{a,3}$ is bounded, a
contradiction. Otherwise take $\xi^2=d_3(a_0u)/d_3(u)$. Multiplying the extracted polynomial by $\xi/d_3(u)$ shows that $Q_{\xi a,3}$ is bounded. Theorem~\ref{th:single} now forces
$a=c\chi_\lambda$ with $c\ne0$. Thus $\Cop(f)=\Psi\circ(U_\lambda f)$
where $\Psi(w)=c\Phi(w)-\Phi(cw)$. Since $U_\lambda$ is onto,
$\Psi\circ g\in\X$ for every $g\in\X$. Apply Theorem~\ref{th:entire}(i)
with multiplier sequence identically one. Every block condition in
degree at least two fails, so $\Psi$ is affine. Its linear coefficient
is zero, proving \eqref{eq:exact}. The converse and the constant value
follow by substitution. Continuity follows from the two cases.
\end{proof}

\begin{example}
For $a=-\chi_\lambda$ and $\Phi(w)=1+\sinh w$, the difference equals
$-2$ although $\Nop$ does not map $\X$ into itself. For $\Phi(w)=\cosh w$ the difference also fails to map $\X$ into itself.
\end{example}

\subsection{Exponential superposition}
For $\Phi(w)=e^w$ put $\delta_0=s/(s+1)$. Theorem~\ref{th:entire}
yields the equivalence
\[
 \Nop(\X)\subset\X
 \quad\Longleftrightarrow\quad
 |a_n|=O(e^{-c n^{\delta_0}})\quad\text{for some }c>0.
\]
Boundedness and compactness are each equivalent to the same estimate
for every $c>0$.

Indeed, inclusion gives $B_m(a)\le A^m m!$ for some $A>0$ and all
$m\ge2$. In the bounded case this holds for every $A>0$ and all
sufficiently large $m$. Whenever this bound holds and $m\le N$,
we obtain, for $n\in I_N$,
\[
 |a_n|\le (m/N)^{\beta_m} A^m m!
 \le (N/m)^{s+1/2}\left(\frac{A m^{s+1}}{N^s}\right)^m .
\]
Fix $\eta>0$ with $A\eta^{s+1}\le1/2$. For large $N$ take
$m=\lfloor\eta N^{\delta_0}\rfloor$. Since $n<2N$, the bound is
$O(e^{-c n^{\delta_0}})$ for any $0<c<2^{-\delta_0}\eta\log 2$.
In the bounded case $\eta$ may be arbitrarily large. Conversely, the estimate for a given $c$
implies
\[
 B_m(a)\le\nm a_\infty+C_c m^{-\beta_m}
 \left(\frac{s(m-1)}{c\delta_0 e}\right)^{s(m-1)/\delta_0}
\]
by maximizing $N^{s(m-1)}e^{-cN^{\delta_0}}$. Stirling's formula gives
$L_{\Phi,a}\le C_s c^{-(s+1)}$, as required.

In particular, for $a_n=\exp(-\tau n^\delta)$, $\tau,\delta>0$,
inclusion fails when $\delta<\delta_0$. At equality the map is
everywhere defined and continuous but unbounded on some ball. For
$\delta>\delta_0$ it is compact. Theorem~\ref{th:commute} gives the same conclusions for $\Cop$.

On $H^2$ the inclusion criterion also follows from the multiplier
theorem of Me\v{s}trovi\'c and Subbotin \cite[Theorem~1]{MS} for the
Privalov class $N^2$. In fact, writing $\exp H^2=\{e^f:f\in H^2\}$,
we have $N^2=\exp H^2-\exp H^2$. One inclusion follows from
$\log^+|e^f-e^g|\le\log 2+|f|+|g|$. Conversely, for $h\in N^2$ the
functions $\log^+|h(r\,\cdot)|$ are bounded in $L^2(\T)$ by definition.
Along some $r_k\uparrow1$ they converge weakly to $v\in L^2(\T)$.
With $P$ denoting Poisson extension, subharmonicity gives
\[
 \log^+|h(z)|\le P[\log^+|h(r_k\,\cdot)|](z/r_k)
 \longrightarrow P[v](z)
\]
for fixed $z\in\D$ and $r_k>|z|$, since the Poisson kernels converge
in $L^2$. The analytic function $F$ with real part $P[v]$ and
$\Im F(0)=0$ belongs to $H^2$ by Parseval's identity. Thus $b=he^{-F}$
satisfies $\nm b_\infty\le1$, and the principal logarithm gives
$h=e^{F+\log(2+b)}-e^{F+\log 2}$ with $\log(2+b)\in H^\infty$.
By linearity, $\Nop(H^2)\subset H^2$ is equivalent to $T_a(N^2)\subset H^2$,
which gives the exponent $1/3$ by \cite[Theorem~1]{MS}. For $\gamma=1/2$,
Rodikova's theorem on area Privalov classes
\cite[Theorem~3.1 and Remark~3.1]{Rod} gives the sufficient condition
since $\log^+|e^f|\le |f|$.

More generally, for $\alpha=2s-2>-1$, Jarchow, Montesinos, Wirths
and Xiao \cite[Theorem~2.1]{JMWX} characterize coefficient multipliers
from the class of analytic $h$ with
$\log^+|h|\in L^2((\alpha+1)(1-|z|^2)^\alpha\dd A)$ to $A^2_\alpha$
by the same decay with exponent $\delta_0$. This gives sufficiency
for inclusion on $\X$. For $p=2$ their proof of necessity uses the functions
$\exp(c(1-\rho)^s(1-\rho z)^{-2s})-1$, where $0<\rho<1$ and $c>0$
is fixed.

The lower estimate in \cite[Lemma~4.3]{JMWX} requires a restriction
on the parameters. For $d,r>0$ and $n\ge1$ write
\[
 c_n(r)=[z^n]\exp\big(r(1-z)^{-d}\big),\qquad
 x=(rn^d/d^d)^{1/(d+1)}.
\]
No positive constant $K$ independent of $0<r\le r_0$ can give
$c_n(r)\ge K e^x$ for all $n$, since $c_1(r)=dr e^r\to0$ as
$r\downarrow0$. For $x\ge1+1/d$, however,
\[
 c_n(r)\gtrsim_d n^{-1}e^{(d+1)x}.
\]
Indeed, take $k=\lfloor x\rfloor$ and retain the $k$th term in the
exponential series. As $dk\ge1$, Jensen's inequality for the probability
density $t^{n-1}e^{-t}/\Gamma(n)$ of mean $n$ gives
$\Gamma(n+dk)/\Gamma(n)\ge n^{dk}$. Stirling's inequalities now give
\[
 c_n(r)\ge\frac{r^k\Gamma(n+dk)}{k!\,\Gamma(dk)\Gamma(n+1)}
 \gtrsim_d\frac1n\left(\frac{ex}{k}\right)^{(d+1)k}
 \gtrsim_d \frac{e^{(d+1)x}}n .
\]
In \cite[pp.~577--578]{JMWX}, for $1\le p<\infty$ the parameters are
$d=2(\alpha+2)/p$, $r=c(1-\rho)^{d/2}$ with $c>0$ fixed, and
$1-\rho\approx n^{-2/(d+2)}$.
Thus $x\approx n^{d/(d+2)}$ and $e^{dx}\ge n$ for large $n$.
This gives the required bound after multiplication by $\rho^n$ and
leaves the conclusion of \cite[Theorem~2.1]{JMWX} unchanged.

\subsection{Exponential images of fixed balls}

At a fixed radius the relevant frequency intervals have the same
lengths, up to constants, as those for exponential weights. For $\exp(-R/(1-r^2)^s)$ the block
endpoints in \cite[Theorem~4.2]{BLTH} have the form
$C_1k^{2+2/s}-C_2k^2+O(1)$, giving gaps of order $j^{(s+2)/(2s+2)}$
near $j$. For the related weights $\exp(-a/(1-r)^b)$, $0<b\le2$,
see \cite[Theorem~2.2]{BT}. For exponentials on a fixed ball we
need an upper bound summable over the blocks and a single function
giving the lower bound throughout each window.

Equivalent norms can give different answers at the same radius.
Fix positive weights $w_n\approx(n+1)^{1-2s}$, where $s=\gamma+1/2$.
Let $X(w)$ denote $\X$ endowed with the norm
$\nm f_w^2=\sum_{n\ge0}w_n|\widehat f(n)|^2$. In particular, the
normalized integral norm in $A^2_{2s-2}$, $s>1/2$, corresponds to
$w_n=\Gamma(2s)\Gamma(n+1)/\Gamma(n+2s)$. For $R>0$ put
\[
 K(z)=\sum_{n\ge0}\frac{z^n}{w_n},\qquad
 B(t)=\sqrt{K(e^{-1/t})},\qquad
 H_R(n)=\inf_{t>0}\left(RB(t)+\frac{n}{2t}\right).
\]

\Needspace{10\baselineskip}
\begin{theorem}\label{th:window}
Let $a\in\ell^\infty$ and $R>0$. For positive integers $j$ put
\[
 \kappa=\frac{s+2}{2(s+1)},\qquad W_j=j^\kappa,\qquad
 A_j=\frac1{W_j}\left(\sum_{\substack{n\ge1\\ |n-j|\le W_j}}w_n|a_n|^2
                   e^{2H_R(n)}\right)^{1/2}.
\]
Then
\[
 \sup_{\nm f_w\le R}\nm{T_a(e^f)}_w
 \approx_{R,w} |a_0|+\sup_{j\ge1} A_j .
\]
Both sides may take the value $+\infty$. The image of this ball is relatively compact
in $X(w)$ if and only if $A_j\to0$.
\end{theorem}

\begin{proof}
Write $r_t=e^{-1/(2t)}$ and let $P_t$ be the probability distribution
on the nonnegative integers given by
$P_t(k)=r_t^{2k}/(w_k B(t)^2)$. Denote its mean and variance by
$\mu_t$ and $v_t$ and its characteristic function by $\varphi_t$.
Angular differences are taken modulo $2\pi$ in $[-\pi,\pi]$.
Constants may depend on $R$ and $w$. For $t\ge1$ we have
\[
 B(t)\approx t^s,\quad \mu_t\approx t,\quad v_t\approx t^2,\quad
 \sum_k k^jP_t(k)\lesssim_j t^j\quad(1\le j\le8).
\]
Indeed, $P_t(k)$ is comparable term by term to the coefficients of
$((1-r_t^2)/(1-r_t^2z))^{2s}$ by the binomial series and
$\Gamma(k+2s)/\Gamma(k+1)\approx(k+1)^{2s-1}$. Differentiating this
generating function at $1$ gives mean $2s r_t^2/(1-r_t^2)$, variance
$2s r_t^2/(1-r_t^2)^2$ and moments of order $j$ bounded by $C_j t^j$. The variance
comparison follows by taking the infimum of $\sum_k(k-b)^2 P_t(k)$
over $b\in\mathbb R$. The same comparison gives, for $|\theta|\le\pi$,
\begin{equation}\label{eq:angular}
 1-\Re\varphi_t(\theta)
 \gtrsim 1-\left(1+\frac{2r_t^2(1-\cos\theta)}{(1-r_t^2)^2}\right)^{-s}
 \gtrsim\min(1,t^2\theta^2)
\end{equation}
by summing against $1-\cos(k\theta)$.

Set $J(t)=RB(t)\mu_t$. Differentiating the convergent series gives
$B'(t)=B(t)\mu_t/(2t^2)$ and $\mu_t'=v_t/t^2$. Hence $J$ increases
strictly from zero to infinity, and for $t\ge1$,
\[
 J(t)\approx t^{s+1},\qquad
 J'(t)=RB(t)(v_t+\mu_t^2/2)/t^2\approx t^s.
\]
The derivative of $RB(t)+n/(2t)$ is $(J(t)-n)/(2t^2)$, so the minimum
for $n>0$ occurs at $t_n=J^{-1}(n)$.

For $f=Rg$ with $\nm g_w\le1$ let
$k_{t,\theta}(z)=K(r_t e^{-i\theta}z)/B(t)$ and
$d_t=\min_\theta\nm{g-k_{t,\theta}}_w$. These normalized reproducing
kernels satisfy
\[
 \Re f(r_t e^{i\theta})\le RB(t)
 \left(1-\tfrac12\nm{g-k_{t,\theta}}_w^2\right).
\]
If $\theta_t$ attains the minimum, the distance on the right is at least
half the distance between $k_{t,\theta_t}$ and $k_{t,\theta}$. The square
of the latter distance equals $2(1-\Re\varphi_t(\theta-\theta_t))$.
Combining \eqref{eq:angular} with the lower bound $d_t$ and using Cauchy's
formula at $r_{t_n}$, we obtain for $t_n\ge1$
\begin{equation}\label{eq:pointwindow}
 |[z^n]e^f|\lesssim
 e^{H_R(n)} t_n^{-1-s/2}e^{-c t_n^s d_{t_n}^2}.
\end{equation}
Indeed, the angular integral is bounded by a constant times
$\int_0^{1/t}\exp(-ct^{s+2}v^2)\,dv+\exp(-ct^s)\lesssim t^{-1-s/2}$.

The estimate \eqref{eq:pointwindow} is largest when $g$ is close to
a normalized kernel. To control how often this can occur, put $L(h)=\log K(e^{-h})$. Since
$L''(h)=v_{1/h}\gtrsim h^{-2}$ on $(0,1]$, $L(h)+c\log h$ is convex
there for some $c>0$. Its midpoint inequality at $1/t$ and $1/u$ yields
\[
 |\langle k_{t,\theta},k_{u,\psi}\rangle_w|
 \le \frac{K(r_t r_u)}{B(t)B(u)}
 \le\left(\frac{2\sqrt{tu}}{t+u}\right)^c
 \qquad(t,u\ge1).
\]
Taking the minimizing angles and using $1-(1-x)^{c/2}\gtrsim x$
for $0\le x\le1$, we get $d_t+d_u\gtrsim |t-u|/(t+u)$ by the
triangle inequality.

We use a disjoint partition $\mathcal J$ of the positive integers.
Starting at $j=1$, take $I=[j,j+\lfloor W_j\rfloor)\cap\NN$ and
repeat at the next unused integer. For a sequence $x$ put
\begin{equation}\label{eq:hullnorm}
 \Lambda_R(x)=|x_0|+\sum_{I\in\mathcal J}
    \max_{n\in I} W_n e^{-H_R(n)}|x_n|.
\end{equation}
To count the blocks, use the coordinate $y_n=n^{1-\kappa}$.
Consecutive block starts have $y$-coordinates separated by distances
comparable to one, by the mean value theorem. For $t_n\ge1$,
$y_n\approx t_n^{s/2}$ and $W_n\approx t_n^{1+s/2}$. Moreover,
\[
 d_{t_n}+d_{t_j}\gtrsim\frac{|y_n-y_j|}{y_n+y_j}
 \qquad(t_n,t_j\ge1).
\]
Indeed, radial separation gives this at once if one radius parameter
is at least twice the other. Otherwise use
$(J^{1-\kappa})'(t)\approx t^{s/2-1}$ between $t_n$ and $t_j$.

For $L\ge1$, the indices with $t_n\ge1$ and $y_nd_{t_n}\le L$
meet only $O(L)$ blocks. Indeed, if $y_n\le y_j$ are two such coordinates, then
\[
 \tfrac13\min(y_n,y_j-y_n)
 \le y_n\,\frac{y_j-y_n}{y_j+y_n}
 \lesssim y_n(d_{t_n}+d_{t_j})\le 2L.
\] Thus those with $y_n>CL$ lie
in one interval of length $O(L)$ in the $y$-coordinate for sufficiently
large $C$, and the others lie in $[0,CL]$.
Each block has bounded length in this coordinate. In each block
choose an index attaining the maximum in \eqref{eq:hullnorm}.
Grouping the chosen indices by $l\le y_nd_{t_n}<l+1$ in
\eqref{eq:pointwindow} now gives
\[
 \Lambda_R(\widehat{e^f})\lesssim
 1+\sum_{l\ge0}(l+1)e^{-cl^2}\lesssim1 .
\]
Cauchy's estimate at radius $1/2$ accounts for the constant term and
the finitely many $n$ with $t_n<1$.

On each block $I$ starting at $j$ we have
\[
 \left(\sum_{n\in I}w_n|a_n x_n|^2\right)^{1/2}
 \le A_j\max_{n\in I}W_n e^{-H_R(n)}|x_n|
\]
since $I$ lies in the $j$th window and $W_n\ge W_j$. Taking
$x=\widehat{e^f}$ and summing proves the upper estimate. If $j_0$ is a block start, summing from $j_0$ onwards gives
$\nm{\Pi_{[j_0,\infty)}T_a(e^f)}_w\le C\sup_{j\ge j_0}A_j$.
This proves relative compactness when $A_j\to0$.

For the lower estimate we use $f=Rk_{t,0}$ with $t=t_j$ on the
whole $j$th window. Its exponential has nonnegative coefficients
which, after rescaling, form a compound Poisson distribution. Put
$\lambda=RB(t)$, $p_n=e^{-\lambda}r_t^n[z^n]e^f$ and
$\sigma^2=\lambda\sum_k k^2P_t(k)\approx t^{s+2}$. The generating
function $\sum_n p_n z^n=\exp(\lambda(\sum_k P_t(k)z^k-1))$ gives
\[
 \sigma p_n=\frac1{2\pi}
 \int_{-\pi\sigma}^{\pi\sigma}
 e^{-iy(n-j)/\sigma}
 \exp\left\{\lambda\left(\varphi_t(y/\sigma)-1
              -i\mu_t y/\sigma\right)\right\}\,dy,
\]
since $j=\lambda\mu_t$. For fixed $y$ the exponent in braces equals
$-y^2/2+O(|y|^3/\sqrt\lambda)$ by the third moment bound.
On $|y|\le\sigma/t$ the modulus of this exponential is at most
$e^{-cy^2}$ by \eqref{eq:angular}, and the remaining integral is
$O(\sigma e^{-c\lambda})$. Thus the second factor, extended by zero,
converges to $e^{-y^2/2}$ in $L^1(\mathbb R)$. Fourier inversion gives
\[
 \sup_{n\ge0}\left|\sigma p_n-
 \frac{1}{\sqrt{2\pi}}\exp\left(-\frac{(n-j)^2}{2\sigma^2}\right)\right|
 \longrightarrow0 .
\]
Since $\sigma\approx W_j$, the Gaussian is bounded below by a
positive constant on the window. Hence for all large $j$ and all
$|n-j|\le W_j$,
\[
 [z^n]e^f=e^{\lambda+n/(2t)}p_n
 \gtrsim W_j^{-1}e^{H_R(n)}.
\]
Taking the norm on this window proves the lower estimate for large $j$.
Test $f=Rz/\sqrt{w_1}$ for the remaining windows and $|a_0|$.
Since $j-W_j\to\infty$, relative compactness forces $A_j\to0$
by the window lower bound.
\end{proof}

\begin{corollary}\label{cor:ball}
With $R$, $a$ and $A_j$ as in Theorem~\ref{th:window}, let $\Phi(\zeta)=e^\zeta$.
The image of the closed $R$-ball of $X(w)$ under $\Cop$ is bounded if
and only if $a=\chi_\lambda$ for some $\lambda\in\T$ or
$\sup_j A_j<\infty$. It is relatively compact if and only if
$a=\chi_\lambda$ for some $\lambda\in\T$ or $A_j\to0$.
\end{corollary}
\begin{proof}
By $J(t)\approx t^{s+1}$ and $B(t)\approx t^s$ for large $t$ we have
$H_R(n)\approx n^{\delta_0}$ for $n\ge1$. Thus bounded $A_j$ imply
$|a_n|\lesssim W_n w_n^{-1/2}e^{-H_R(n)}$ for $n\ge1$, so the blocks
$D_3(a;N)$ are bounded. Whenever these blocks are bounded,
Lemma~\ref{lem:second} makes $f\mapsto e^{T_af}$ compact, and the
conclusions follow from Theorem~\ref{th:window}.

Conversely, suppose the image under $\Cop$ is bounded. For $\nm g_w\le1$
take the Fourier coefficients of orders $m=2,3$ of
$\Pi_{\le l}\Cop(R e^{i\theta}g)$ as in Lemma~\ref{lem:project}.
They equal $(R^m/m!)\Pi_{\le l}Q_{a,m}(g)$ and are bounded uniformly
in $l$ and $g$. Letting $l\to\infty$ and using homogeneity and norm
equivalence gives boundedness of $Q_{a,2}$ and $Q_{a,3}$ on $\X$.
If $D_3(a;N)$ is unbounded, Theorem~\ref{th:single} forces $a=\pm\chi_\lambda$, and
the quadratic assertion excludes the negative sign. For a rotation the
difference vanishes.
\end{proof}

\begin{corollary}\label{cor:critical}
Fix $R_*>0$ and $q\in\mathbb R$. On $X(w)$ consider the symbol
\[
 a_n=(n+1)^q e^{-H_{R_*}(n)},\qquad
 q_*=\gamma+\kappa/2 .
\]
For both $f\mapsto T_a(e^f)$ and $f\mapsto T_a(e^f)-e^{T_af}$ the
image of the closed $R$-ball is relatively compact for $R<R_*$ and
unbounded for $R>R_*$. At $R=R_*$ the image is relatively compact for
$q<q_*$, bounded but not relatively compact for $q=q_*$, and unbounded
for $q>q_*$.
\end{corollary}
\begin{proof}
The symbol decays exponentially in $n^{\delta_0}$, so both maps are
everywhere defined by the inclusion criterion above. For $R>R_*$,
evaluating the infimum for $H_{R_*}$ at the minimizing point $t_n$
for $H_R$ gives
\[
 H_R(n)-H_{R_*}(n)\ge(R-R_*)B(t_n)\gtrsim n^{\delta_0}.
\]
Interchanging the radii gives the reverse comparison for $R<R_*$.
At equality the exponentials cancel, and $n\approx j$ on large windows
gives $A_j\approx j^{q-\gamma}W_j^{-1/2}=j^{q-q_*}$. Apply
Theorem~\ref{th:window} and Corollary~\ref{cor:ball}.
\end{proof}

For the normalized integral norm on $A^2_\alpha$ we have
$s=(\alpha+2)/2$ and $\gamma=(\alpha+1)/2$. In particular,
\[
 B(t)=(1-e^{-1/t})^{-s},\qquad
 \delta_0=\frac{\alpha+2}{\alpha+4},\qquad
 \kappa=\frac{\alpha+6}{2(\alpha+4)}.
\]
Thus $q_*(\alpha)=(\alpha+1)/2+(\alpha+6)/(4(\alpha+4))$.
To decide when the leading term of $H_R(n)$ suffices, put
\[
 (C,b)=
 \begin{cases}
 (1,s/2),& H^2\ (s=1/2)\ \text{or }A^2_{2s-2}\ (s>1/2)
             \text{ with integral norm},\\
 (\sqrt{\Gamma(2s)},1/2),& \X\ (s>1/2)\text{ with coefficient norm}.
 \end{cases}
\]
Put $u=(n/(2sCR))^{1/(s+1)}$. As $n\to\infty$,
\begin{equation}\label{eq:secondphase}
 H_R(n)=(s+1)CRu^s+bCRu^{s-1}+O(u^{s-2}+u^{-s}).
\end{equation}
For the first pair the error is $O(u^{s-2})$.

Indeed, in the first case $B(t)=(1-e^{-1/t})^{-s}
=t^s(1+s/(2t)+O(t^{-2}))$. In the second case let
$h=1/t$ and $g(x)=x^{2s-1}e^{-x}$. Then
\[
 B(t)^2=e^h t^{2s}h\sum_{k\ge1}g(kh),\qquad
 h\sum_{k\ge1}g(kh)=\Gamma(2s)+O(h^2+h^{2s}).
\]
To see the error bound, use the trapezoidal rule. The error on $[0,h]$
is $O(h^{2s})$, and on $[h,\infty)$ it is at most
$(h^2/8)\int_h^\infty |g''(x)|\,dx=O(h^2+h^{2s})$ by two integrations
by parts on each subinterval. For $s=1$ the coefficient of $x^{2s-3}$
in $g''$ vanishes. Consequently
$B(t)=Ct^s(1+b/t+O(t^{-2}+t^{-2s}))$.
Since $t_n\approx u$, it suffices to minimize over $t=uy$ with $y$
in a fixed compact subinterval of $(0,\infty)$ containing $1$ and $t_n/u$.
After division by $CRu^s$ the phase is
\[
 y^s+s/y+(b/u)y^{s-1}+O(u^{-2}+u^{-2s}).
\]
On this interval $y^s+s/y-(s+1)\gtrsim (y-1)^2$ and
$|y^{s-1}-1|\lesssim |y-1|$. Completing the square and testing $y=1$
give \eqref{eq:secondphase}, with the indicated smaller error in the
first case.

\begin{figure}[htbp]
\centering
\begin{tikzpicture}[x=17mm,y=15mm,>=Latex,font=\small,
  declare function={threshold(\x)=(\x+1)/2+(\x+6)/(4*(\x+4));}]
 \foreach \shift/\stop in {0/2,4.12/0}{
  \begin{scope}[shift={(\shift,0)}]
   \fill[black!12] (-1,0) -- plot[domain=-1:\stop,samples=61]
    (\x,{threshold(\x)}) -- (\stop,0) -- cycle;
   \foreach \y in {1,2}{
     \draw[black!22,very thin] (-1,\y)--(2,\y);
     \draw (-1,\y)--(-1.065,\y) node[left] {$\y$};
   }
   \draw[black!55,densely dashed] (0,0)--(0,2.08);
   \draw[->] (-1,0)--(-1,2.22) node[above] {$q$};
   \draw[->] (-1,0)--(2.21,0) node[right] {$\alpha$};
   \foreach \x in {-1,0,1,2}
     \draw (\x,0)--++(0,-.069) node[below] {$\x$};
   \draw[transfer,line width=1.25pt] plot[domain=-1:\stop,samples=61]
      (\x,{threshold(\x)});
   \foreach \x in {-1,0}
     \fill[transfer] (\x,{threshold(\x)}) circle[radius=1.85pt];
   \node[above left=1pt,inner sep=1.5pt] at (0,.875) {$\frac78$};
   \node[left=1pt,inner sep=1.5pt] at (-1,{threshold(-1)}) {$\frac5{12}$};
  \end{scope}
 }
 \node at (.6,2.47) {$(n+1)^q e^{-H_{R_*}(n)}$};
 \node at (4.72,2.47) {$(n+1)^q e^{-\tau n^{\delta_0}}$};
 \node[transfer,above left,inner sep=1pt] at (1.59,{threshold(1.59)})
   {$q_*(\alpha)$};
\end{tikzpicture}
\caption{Critical balls for the integral norm, shown for
$-1\le\alpha\le2$ and $0\le q\le2$, with $\alpha=-1$ denoting $H^2$.
The image is relatively compact in the shaded region, bounded but not
relatively compact on the heavy curve, and unbounded elsewhere.
On the right the shading includes $\alpha=0$, $q<7/8$.}\label{fig:critical}
\end{figure}
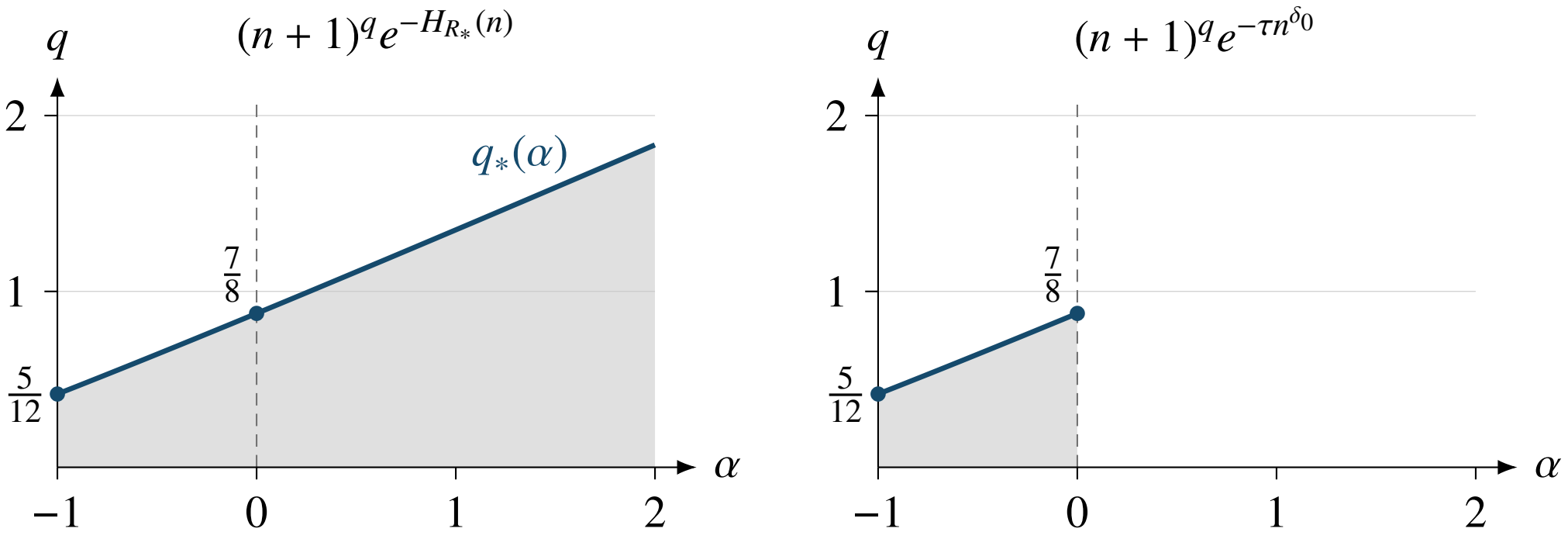

\begin{example}\label{ex:phaseweight}
Let $\tau>0$, $a_n=(n+1)^q e^{-\tau n^{\delta_0}}$ and
$R_*=(2s)^s(\tau/(s+1))^{s+1}/C$. For either norm above the conclusions
of Corollary~\ref{cor:critical} hold away from $R_*$. At $R_*$ they
hold for $s\le1$, with $R_*=(2\tau/3)^{3/2}$ and $q_*=5/12$
on $H^2$. For $s>1$ (that is, $\alpha>0$ on $A^2_\alpha$) the
image is unbounded for every $q$. In fact the leading term of
\eqref{eq:secondphase} at $R_*$ equals $\tau n^{\delta_0}$. The
remainder after this leading term is bounded for $s\le1$. For $s>1$
it is positive and comparable to $n^{(s-1)/(s+1)}$, so even the central
term in each large window forces $A_j\to\infty$.
Figure~\ref{fig:critical} compares the two choices of exponent.
\end{example}

At $R=R_*$ restrict the symbol in Corollary~\ref{cor:critical}
to powers of two. Each large window contains at most one such index,
so $A_j\lesssim j^{q-\gamma-\kappa}$. For $q_*<q<\gamma+\kappa$
this changes an unbounded image into a relatively compact one.

Even sharp estimates for individual coefficients cannot replace
the window test. Take $a_0=0$ and $a_n=W_n^{3/4}w_n^{-1/2}e^{-H_R(n)}$
for $n\ge1$. The proof of Theorem~\ref{th:window} gives
$\sup_{\nm f_w\le R}\sqrt{w_n}|a_n[z^n]e^f|\approx W_n^{-1/4}\to0$,
yet $A_j\approx W_j^{1/4}\to\infty$.

\subsection{The closed absolutely convex solid hull and extremal coefficients}

A set of sequences is solid if it contains $y$ whenever it contains
$x$ and $|y_n|\le|x_n|$ for all $n$. The ordinary solid hull
\cite{Naw} uses domination by one sequence. Here we also take absolutely
convex combinations and coordinatewise limits. For a related sum of
block maxima in the solid BK-hull of a weighted Bergman space, see
\cite[Theorem~3.4]{BLT}.

\begin{corollary}\label{cor:hull}
Let $\mathcal S_R$ be the smallest coordinatewise closed, absolutely
convex solid set containing $\{\widehat{e^f}:\nm f_w\le R\}$.
For $\Lambda_R$ as in \eqref{eq:hullnorm} and some $C=C(R,w)$,
\[
 \{x:\Lambda_R(x)\le C^{-1}\}\subset\mathcal S_R
 \subset\{x:\Lambda_R(x)\le C\}.
\]
\end{corollary}
\begin{proof}
The set $\{\Lambda_R\le C\}$ is solid and absolutely convex.
It is coordinatewise closed since the finite partial sums in
\eqref{eq:hullnorm} are continuous. The right-hand inclusion now
follows from the proof of Theorem~\ref{th:window}.
For every block $I$ starting at a sufficiently large $j$, the single
test $f=Rk_{t_j,0}$ gives
$[z^n]e^f\gtrsim e^{H_R(n)}/W_n$ for every $n\in I$.
For the remaining blocks use $Rz/\sqrt{w_1}$, and for the constant
term use $f=0$. By solidity each block of $x$ thus belongs to
$\mathcal S_R$ multiplied by a constant times its contribution to
$\Lambda_R(x)$. Absolute convexity gives the assertion for finite
sums of blocks, and closure gives it for $x$.
\end{proof}

The closure matters. Choose $n_j=2^j$ for $j\ge1$ and let
$x_{n_j}=j^{-2}e^{H_R(n_j)}/W_{n_j}$, with other entries zero.
Then $\Lambda_R(x)<\infty$, so a positive multiple of $x$ belongs to
$\mathcal S_R$. By polynomial density, $k_{t,\theta}\to0$ weakly,
uniformly in $\theta$ as $t\to\infty$. Thus for each fixed $g$ in the
unit ball, $d_t^2\to1+\nm g_w^2$.
By \eqref{eq:pointwindow},
$W_n e^{-H_R(n)}|[z^n]e^{Rg}|\lesssim e^{-c n^{\delta_0}}$ for all
sufficiently large $n$. Even a finite sum of such coefficient moduli
cannot dominate any positive multiple of $x$.

With $r_t=e^{-1/(2t)}$, consider the unit ball defined by
$\sup_{t>0,\,|z|=r_t}|g(z)|e^{-RB(t)}\le1$. It contains every
$e^f$ above by the point evaluation inequality. Its largest possible
$n$th coefficient modulus is $e^{H_R(n)}$, by Cauchy's estimate and
the monomial $e^{H_R(n)}z^n$. For the exponential image the corresponding
quantity is comparable to $e^{H_R(n)}/W_n$ for $n\ge1$. Thus passing
to the full weighted ball loses a factor of order $W_n$.

A general inequality of Burbea \cite[p.~261]{Burbea}, applied to
the kernel $hK(z\bar w)$ and the exponential function, gives
\[
 \sum_{j\ge0}\frac{|[z^j]e^f|^2}{[z^j]e^{hK}}\le e^{R^2/h}
 \qquad(h>0,\ \nm f_w\le R).
\]
At $t=t_n$ take $h=R/B(t)$. With $p_n$ from the lower estimate in
Theorem~\ref{th:window} at $j=n$, we have
$[z^n]e^{hK}=e^{RB(t)+n/t}p_n$. The single term of the inequality
then gives $e^{H_R(n)}\sqrt{p_n}$ as an upper bound. The extremal
coefficient has order $e^{H_R(n)}p_n$.
Keeping the phase in Cauchy's integral gives the leading constant
and identifies the sequences that attain it asymptotically.

\begin{proposition}\label{prop:sharp}
With the notation of Theorem~\ref{th:window} put $t=t_n$,
$\lambda=RB(t)$ and $\sigma_n^2=\lambda\sum_k k^2P_t(k)$. As $n\to\infty$,
\[
 \sqrt{2\pi}\,\sigma_n e^{-H_R(n)}
 \sup_{\nm f_w\le R}|[z^n]e^f|=1+O(\lambda^{-1}).
\]
For $\nm{f_n}_w\le R$, the ratio of $|[z^n]e^{f_n}|$ to the supremum
above tends to one if and only if
\[
 \lambda-\max_\theta\Re f_n(r_t e^{i\theta})\longrightarrow0 .
\]
\end{proposition}
\begin{proof}
Write $\sigma=\sigma_n$ and $f=Rg$. Rotation preserves the coefficient
modulus, so we may assume that $F(\theta)=f(r_t e^{i\theta})$ has
maximal real part at zero. Put
\[
 D=\lambda-\Re F(0),\qquad \xi=(\Im F'(0)-n)/\sigma.
\]
The closest kernel is now $k_{t,0}$, and
$2D=\lambda(1-\nm g_w^2+d_t^2)$. At zero the $j$th angular
derivative of $Rk_{t,0}(r_t e^{i\theta})$ is $\lambda\sum_k(ik)^jP_t(k)$.
The first two derivatives are $in$ and $-\sigma^2$, and the third
is purely imaginary.
By Cauchy--Schwarz and $\sum_k k^{2j}P_t(k)\lesssim t^{2j}$ for
$j\le4$, the $j$th derivative of $F(\theta)-Rk_{t,0}(r_t e^{i\theta})$
at zero is $O(\lambda t^j d_t)$, while
$\sup_\theta |F^{(j)}(\theta)|\lesssim\lambda t^j$.
In particular, $|\xi|\le\sqrt\lambda\,d_t\le\sqrt{2D}$ by the exact
second moment.

For real $y$ set
\[
 A=F(y/\sigma)-\lambda-iny/\sigma,\qquad
 A_0=F(0)-\lambda+i\xi y-y^2/2 .
\]
Cauchy's formula gives
\[
 \sqrt{2\pi}\,\sigma e^{-H_R(n)}[z^n]e^f
 =\frac1{\sqrt{2\pi}}\int_{-\pi\sigma}^{\pi\sigma}e^A\dd y.
\]
Since $\Re F'(0)=0$ and $\sigma\approx t\sqrt\lambda$, Taylor's formula
on $|y|\le\sigma/t$ yields
\[
 \begin{aligned}
 |A-A_0|&\lesssim d_t y^2+|y|^3/\sqrt\lambda,\\
 |\Re(A-A_0)|&\lesssim d_t(y^2+|y|^3/\sqrt\lambda)+y^4/\lambda .
 \end{aligned}
\]
By maximality $\Re A\le-D$, and \eqref{eq:angular} gives
$\Re A\le-cy^2$ as in \eqref{eq:pointwindow}. Hence
$\max(\Re A,\Re A_0)\le-D/2-c' y^2$ for some $c'>0$.
Integrating $|e^A-e^{A_0}|\le|A-A_0|\exp(\max(\Re A,\Re A_0))$ over this
interval gives
$O(e^{-D/2}(d_t+\lambda^{-1/2}))=O(\lambda^{-1/2})$.
The tails of both integrals are $O((1+\sigma)e^{-c\lambda})$
by \eqref{eq:angular} and Gaussian decay. Integrating $e^{A_0}$ over
$\mathbb R$ and taking moduli gives, uniformly on the ball,
\[
 \sqrt{2\pi}\,\sigma e^{-H_R(n)}|[z^n]e^f|
 =e^{-D-\xi^2/2}+O(\lambda^{-1/2}).
\]
This proves the criterion for asymptotic equality, since $\xi^2\le2D$
and the kernel realizes $D=0$.

To sharpen the error for the supremum, integrate $e^{\Re A}$ and
use the second Taylor estimate. The normalized modulus is at most
\[
 e^{-D}+C e^{-D/2}\big(\sqrt{D/\lambda}+\lambda^{-1}\big)
 +O((1+\sigma)e^{-c\lambda})\le1+O(\lambda^{-1}),
\]
since $1-e^{-D}\ge De^{-D/2}$. For $f=Rk_{t,0}$ we have
$D=d_t=\xi=0$ and $|\Im A|\lesssim |y|^3/\sqrt\lambda$.
Integrating $e^{\Re A}\cos(\Im A)$ and using
$1-\cos u\le u^2/2$ gives the lower bound $1-O(\lambda^{-1})$.
\end{proof}

Closeness to a normalized kernel alone does not suffice. For large $n$
take $f_n=(1-\lambda^{-1})Rk_{t_n,0}$. Then $\lambda d_{t_n}^2\to0$,
but $D=1$ and $\xi=-n/(\lambda\sigma_n)\to0$. The limiting ratio is
$e^{-1}$.

For $H^2$ and the normalized integral norm on $A^2_{2s-2}$, the
negative binomial formula for $P_{t_n}$ gives
$\sigma_n^2=n(1+(2s+1)/(e^{1/t_n}-1))$. In particular, on $H^2$,
$t_n/(n/R)^{2/3}\to1$ by the formula for $J$. Combining
\eqref{eq:secondphase} and Proposition~\ref{prop:sharp} yields
\[
 \sup_{\nm f_{H^2}\le R}|[z^n]e^f|=
 \left(\frac{R^{1/3}}{2\sqrt{\pi}}+o(1)\right)
 n^{-5/6}\exp\left(\tfrac32 R^{2/3}n^{1/3}\right).
\]

\section{Closed range and Hyers--Ulam stability}\label{sec:stable}

A nonzero multiplier on $\X$ has closed range precisely when the
moduli of its nonzero entries are bounded below by a positive constant.
The block condition in Theorem~\ref{th:single} then reduces to counting
these entries. The best lower bound also determines the stability constant.

A bounded linear operator $T:H_1\to H_2$ between Hilbert spaces is
Hyers--Ulam stable if some $K>0$ satisfies
\[
 \dist(f,T^{-1}\{g\})\le K\nm{Tf-g}_{H_2}
 \qquad(f\in H_1,\ g\in\ran T).
\]
Write $K_T$ for the infimum of such $K$. We recall the diagonal
case of the closed range criterion \cite{HiM,HuM}.

\begin{proposition}\label{prop:hus}
Let $T_a:\ell^2(v)\to\ell^2(w)$ be a nonzero bounded diagonal
operator with positive weights and $\nm x_{\ell^2(v)}^2=\sum_n v_n|x_n|^2$.
Set $S=\{n\ge0:a_n\ne0\}$. Then $T_a$ is stable if and only if its range is closed.
Its optimal constant is
\[
 K_{T_a}=\sup_{n\in S}\frac{\sqrt{v_n/w_n}}{|a_n|},
\]
and this supremum is admissible whenever finite.
\end{proposition}
\begin{proof}
For $x\in\ell^2(v)$ and $g\in\ran T_a$, the solution of $T_ay=g$ nearest to $x$ agrees with $x$
off $S$ and equals $g_n/a_n$ on $S$. Hence the squared distance from
$x$ to the solution set is $\sum_{n\in S} v_n|a_nx_n-g_n|^2/|a_n|^2$.
Comparison with the squared residual gives the upper bound. Testing
individual coordinates with $g=0$ gives the reverse inequality.
The equivalence with closed range follows from
\cite[Theorem~2.2]{HuM}.
\end{proof}

\Needspace{8\baselineskip}
\begin{remark}\label{rem:wang}
In the notation of \cite{Wang}, $\nm f_{\mathcal D^2}^2
=\sum_{n\ge0}(n+1)|\widehat f(n)|^2$. For a nonzero bounded multiplier
the reciprocal tests and optimal constants in
\cite[Theorems~3.1--3.2, 4.1--4.2, 5.4--5.5 and 6.2--6.3]{Wang}
must be restricted to $S$ when zero coefficients are allowed.
Indeed, Proposition~\ref{prop:hus} gives
\[
 K_{T_a}=\sup_{n\in S}\frac{\eta_n}{|a_n|},\qquad
 \eta_n=
 \begin{cases}
  1,&H^2\to H^2\text{ or }\mathcal D^2\to\mathcal D^2,\\
  (n+1)^{-1/2},&H^2\to\mathcal D^2,\\
  (n+1)^{1/2},&\mathcal D^2\to H^2.
 \end{cases}
\]
Indeed, $g\in\ran T_a$ in \cite[p.~12551]{Wang}, so coordinates off
$S$ impose no constraint. The projection $Pf(z)=(f(z)+f(-z))/2$ on
$H^2$ has $K_P=1$ although all odd entries of its symbol vanish.
For the zero operator every $K>0$ is admissible and $K_T=0$.

For $T_a:\mathcal D^2\to H^2$, boundedness means
$\sup_n |a_n|/\sqrt{n+1}<\infty$. Under the additional assumption
$a\in\ell^\infty$ in \cite[p.~12555]{Wang}, stability forces finite
support. In \cite[Example~6.5]{Wang}, $a_n=\sqrt{n+5}$ is unbounded,
but $T_a$ is bounded and
\[
 K_{T_a}=\sup_{n\ge0}\sqrt{\frac{n+1}{n+5}}=1.
\]
The value $1/\sqrt5$ given there is the first term of this increasing sequence.
\end{remark}

\begin{corollary}\label{th:stable}
Suppose $T_a:\X\to\X$ is bounded with closed range and
put $S=\{n\ge0:a_n\ne0\}$. Then $Q_{a,m}$ is compact if and only if $T_a$ has finite rank or
$a=c\chi_\lambda$ with $\lambda\in\T$ and $c^{m-1}=1$.
If $T_a$ has infinite rank, boundedness of $Q_{a,m}$ is characterized
as follows.
\begin{itemize}
\item[\rm (i)] For $m\ge3$, it is equivalent to $a=c\chi_\lambda$ with
$\lambda\in\T$ and $c^{m-1}=1$.
\item[\rm (ii)] For $m=2$ and $\gamma>0$, it is equivalent to
$a=\chi_\lambda+e$ with $\lambda\in\T$ and $e\in\ellg$.
\item[\rm (iii)] For $m=2$ and $\gamma=0$, either the representation
in {\rm(ii)} or the condition $\sup_N\#(S\cap I_N)<\infty$ is necessary
and sufficient.
\end{itemize}
\end{corollary}
\begin{proof}
If $S$ is finite, both terms are continuous polynomials with
finite-dimensional range. Otherwise Proposition~\ref{prop:hus} gives
$\inf_{n\in S}|a_n|>0$, so $D_m(a;N)\approx_a N^{\beta_m}\sqrt{\#(S\cap I_N)}$.
These quantities cannot tend to zero. They are bounded exactly when
$\beta_m=0$ and the counts in {\rm(iii)} are bounded. Since $\beta_m=0$
only for $m=2$ and $\gamma=0$, the result follows from Theorem~\ref{th:single}.
\end{proof}

\Needspace{5\baselineskip}
\begin{example}
On $H^2$ let $a$ be the indicator of $\{2^j:j\ge0\}$. The operator $T_a$
is an infinite-rank orthogonal projection. Each block contains a single
support point, so $Q_{a,2}$ is bounded but noncompact, and its symbol
cannot be a square-summable perturbation of a rotation. For the same
projection on $\X$ with $\gamma>0$, the quadratic defect fails to map
$\X$ into itself.
\end{example}

\medskip
\noindent\textbf{Conflict of interest.} The author declares no conflict of interest.

\smallskip
\noindent\textbf{Data availability.} No datasets were generated or analysed
during this study.

\hypersetup{urlcolor=black}
\raggedbottom

\end{document}